\documentclass{article}
\usepackage{pslatex,authblk}
\usepackage{amsmath,amssymb,amsthm}
\usepackage[hmarginratio={1:1},vmarginratio={1:1},textwidth=15cm,
  textheight=21cm,heightrounded]{geometry}
\usepackage[numbers,sort&compress]{natbib}
\usepackage[colorlinks,linkcolor=blue,citecolor=blue,urlcolor=blue]{hyperref}

\allowdisplaybreaks[2]
\numberwithin{equation}{section}

\theoremstyle{plain}
\newtheorem{theorem}{Theorem}[section]
\newtheorem{corollary}[theorem]{Corollary}
\newtheorem{lemma}[theorem]{Lemma}
\newtheorem{proposition}[theorem]{Proposition}

\theoremstyle{remark}
\newtheorem{remark}[theorem]{Remark}

\author{Qun Wang\footnote{wangq199@nenu.edu.cn}}
\affil{School of Mathematics and Statistics, Northeast Normal University,
  Changchun 130024, Jilin, PR China}
\author{Xiaojun Chang\footnote{changxj100@nenu.edu.cn}}
\affil{School of Mathematics and Statistics \& Center for Mathematics and
  Interdisciplinary Sciences, Northeast Normal University,
  Changchun 130024, Jilin, PR China}
\title{Infinitely many sign-changing solutions with
arbitrary prescribed mass for the nonlinear Schr\"odinger
equation on bounded domains}
\date{}

\begin{document}
\maketitle
\begin{abstract}
Let $N\ge1$ and let $\Omega\subset\mathbb R^N$ be a bounded
connected Lipschitz domain. We consider the mass-constrained
nonlinear Schr\"odinger equation
\[
 -\Delta u=\omega u+|u|^{p-2}u,\qquad
 u\in H_0^1(\Omega),\qquad
 \int_\Omega |u|^2\,dx=c,
\]
where $\omega\in\mathbb R$ is an unknown Lagrange multiplier.
We assume that $2+\frac{4}{N}\le p<+\infty$, with
$p\le\frac{2N}{N-2}$ if $N\ge3$.
For every prescribed mass $c>0$, we prove the existence
of infinitely many pairs of sign-changing normalized
solutions whose energies tend to infinity.
More precisely, we construct a sequence of such solutions
whose Lagrange multipliers, energies and constrained
Morse indices are asymptotic to $\lambda_k$,
$\frac{c\lambda_k}{2}$ and $k$, respectively, as
$k\to+\infty$, where $\lambda_k$ denotes the $k$-th
Dirichlet eigenvalue of $-\Delta$ on $\Omega$.
When $\Omega$ is a ball in $\mathbb R^N$ with $N\ge2$,
we also obtain infinitely many pairs of nonradial
sign-changing normalized solutions for every prescribed mass.

Our approach combines Galerkin approximation with
a power-type penalization of the mass constraint.
We establish an abstract multiplicity theorem for
constrained critical points of even functionals on
reflexive Banach spaces. A key ingredient is the
simultaneous control of the penalized energy from
above and the augmented Morse index from below,
which enables us to recover the prescribed mass
without any smallness assumption.
\end{abstract}
\begingroup
\par
\endgroup


\pagestyle{plain}
\raggedbottom

\section{Introduction}\label{sec:intro}
Let $\Omega\subset\mathbb R^N$ be a bounded connected Lipschitz
domain with $N\ge1$. We study the existence and
multiplicity of sign-changing solutions to the problem
\begin{equation}\label{eq:problem}
\begin{cases}
 -\Delta u=\omega u+|u|^{p-2}u &\text{in }\Omega,\\
 u=0 &\text{on }\partial\Omega,\\
 \displaystyle\int_\Omega |u|^2\,dx=c,
\end{cases}
\end{equation}
where $c>0$ is prescribed and $\omega\in\mathbb R$ is an unknown parameter.
Throughout the paper, we assume that
\begin{equation}\label{eq:range}
 2+\frac{4}{N}\le p<+\infty
 \quad\text{if }N=1,2,\qquad
 2+\frac{4}{N}\le p\le2^*
 \quad\text{if }N\ge3,
\end{equation}
where $2^*:=\frac{2N}{N-2}$ if $N\ge3$ and $2^*:=+\infty$
if $N=1,2$.

The motivation for studying \eqref{eq:problem} comes
from the search for standing waves
$\psi(t,x)=e^{-i\omega t}u(x)$ of the nonlinear
Schr\"odinger equation
\[
 i\partial_t\psi+\Delta\psi+|\psi|^{p-2}\psi=0
\]
with homogeneous Dirichlet boundary conditions.
In nonlinear optics and Bose--Einstein condensation,
the conserved mass represents the optical power and
the number of particles, respectively
(see \cite{BC,FM,NTV,PV}).

From a variational point of view, weak solutions of
\eqref{eq:problem} correspond to critical points of the functional
\begin{equation}\label{eq:energy}
 J(u):=\frac{1}{2}\int_\Omega|\nabla u|^2\,dx
       -\frac{1}{p}\int_\Omega|u|^p\,dx
\end{equation}
on the mass constraint
\[
 \mathcal S_c:=\left\{u\in H_0^1(\Omega):
 \int_\Omega|u|^2\,dx=c\right\}.
\]
The parameter $\omega$ arises as a Lagrange multiplier.
Such pairs $(u,\omega)$ are called normalized solutions.
A normalized solution is sign-changing if $u^+\not\equiv0$
and $u^-\not\equiv0$, where $u^\pm:=\max\{\pm u,0\}$.

The variational structure of the problem changes at the
mass-critical exponent $2+\frac{4}{N}$.
By the Gagliardo--Nirenberg inequality, $J$ is bounded
from below and coercive on $\mathcal S_c$ for
$2<p<2+\frac{4}{N}$. At $p=2+\frac{4}{N}$,
boundedness from below depends on $c$.
In contrast, if $p>2+\frac{4}{N}$, then $J$ is unbounded
from below on $\mathcal S_c$ for every $c>0$.
The existence and multiplicity of normalized solutions
are thus more delicate in the mass-critical and
mass-supercritical cases.

Much of the literature on normalized solutions concerns
the whole space $\mathbb R^N$; see, for instance,
\cite{BDV,BS2017,BM2021,CLY,J97,JL22,JZZ24,S20,S20critical,WW-2022}
and the references therein.
Among the works dealing with normalized solutions on
bounded domains, we mention
\cite{CLY2026,CRZ-2025,NTV,PV,PVY-2025,SZpositive}.

For sign-changing normalized solutions of nonlinear
elliptic equations and systems in the whole space,
we refer to \cite{FZZZ26,JL19,JL20,XZ23}.
Related multiplicity results have been established for the
Kirchhoff equation on bounded domains \cite{WC} and for
mass-supercritical NLS equations on compact metric graphs
\cite{JS2026}.

For problem \eqref{eq:problem}, De Coster, Dovetta,
Galant and Serra \cite{DCDGS} used an action approach
to obtain a sign-changing normalized solution for every
$c>0$ if $2<p<2+\frac{4}{N}$ and for sufficiently small
$c>0$ if $2+\frac{4}{N}\le p<2^*$.

Song and Zou \cite{SZ,SZcritical} 
investigated the multiplicity of sign-changing
normalized solutions on bounded $C^1$ domains
using genus theory and invariant sets of descending flows.
In \cite[Theorem~1.1]{SZ}, they established the existence
of infinitely many sign-changing normalized solutions
with unbounded energies for every $c>0$ if
$2<p<2+\frac{4}{N}$ and for sufficiently small $c>0$
if $p=2+\frac{4}{N}$.
For the mass-supercritical range
$2+\frac{4}{N}<p<2^*$ and the Sobolev-critical
exponent $p=2^*$, their results in \cite{SZ} and
\cite{SZcritical}, respectively, show that, for every
$j\in\mathbb N$, there exists $c_j>0$ such that
\eqref{eq:problem} admits at least $j$ sign-changing
normalized solutions for every $0<c<c_j$.

More recently, Galant and Weth \cite{GW} developed
a different approach based on ground states of
Nehari--Pankov type.
Their approach yields infinitely many normalized
solutions for arbitrary prescribed mass on compact
metric graphs and for a biharmonic equation on the
two-dimensional torus
(see \cite[Theorems~1.1 and~1.4]{GW}).
For smooth bounded domains, their approach also
provides multiplicity results for more general
nonlinearities that need not be odd.
In the pure power case, \cite[Theorem~1.3]{GW}
implies that, for every $2<p<2^*$ and every
$j\in\mathbb N$, there exists $c_j>0$ such that
\eqref{eq:problem} admits at least $j$ distinct
sign-changing normalized solutions for every
$0<c<c_j$.

We note, however, that in both the mass-critical and
mass-supercritical cases, the above multiplicity results
on general bounded domains require the prescribed mass
to be sufficiently small. Moreover, in the mass-supercritical
case, including the Sobolev-critical case, the mass threshold
may depend on the desired number of solutions.

When $\Omega$ is a ball, Soave \cite{Soave}
established infinite multiplicity for arbitrary
prescribed mass. Using a shooting argument, he
proved that, for every $c>0$ and $2<p<2^*$,
problem \eqref{eq:problem} admits infinitely many
pairs of radial sign-changing normalized solutions,
with the number of simple zeros of their radial
profiles tending to infinity.
For general bounded domains, however, Soave left open
even the existence of a normalized solution for
every prescribed mass when
$2+\frac{4}{N}\le p<2^*$.

Motivated by the above results, particularly those
in \cite{GW,Soave}, we are led to the following
two questions for general bounded domains and $p$
satisfying \eqref{eq:range}.

\medskip
\noindent
\textup{(Q1)} In the mass-supercritical case, does
there exist a fixed mass $c>0$ for which problem
\eqref{eq:problem} admits infinitely many
sign-changing normalized solutions?

\medskip
\noindent
\textup{(Q2)} In the mass-critical and mass-supercritical
cases, does problem \eqref{eq:problem} admit a normalized
solution for every prescribed mass $c>0$?
More strongly, does it admit infinitely many sign-changing
normalized solutions for every $c>0$?
\medskip

Our first main result answers both questions
affirmatively.

\begin{theorem}\label{thm:exist}
Let $\Omega\subset\mathbb R^N$ be a bounded connected
Lipschitz domain and let $p$ satisfy \eqref{eq:range}.
Then for every $c>0$, problem \eqref{eq:problem} admits
infinitely many pairs of sign-changing normalized solutions
$\{(\pm u_j,\omega_j)\}_{j\ge1}$ such that
\[
 J(u_j)<J(u_{j+1})\quad\text{for every }j\ge1,
 \qquad
 \lim_{j\to+\infty}J(u_j)=+\infty.
\]
\end{theorem}

\begin{remark}
\textup{(i)}
In \cite[Remark~1.2(iii)]{Soave}, Soave asked whether
\eqref{eq:problem} admits at least one normalized solution
for every $c>0$ on a general bounded domain when
$2+\frac{4}{N}\le p<2^*$.
Theorem~\ref{thm:exist} resolves this question
and, in fact, establishes infinite multiplicity
even in the Sobolev-critical case.

\textup{(ii)}
In the Sobolev-critical case,
Theorem~\ref{thm:exist} strengthens the multiplicity
result of Song and Zou \cite{SZcritical} in two
respects: it removes the smallness condition on
the prescribed mass and yields infinitely many
sign-changing normalized solutions for each fixed
mass $c>0$.
\end{remark}

An application of Theorem~\ref{thm:exist} on a half-ball with
mass $\frac{c}{2}$, followed by odd reflection, yields the
following result.

\begin{corollary}\label{cor:nonradial}
Let $\Omega\subset\mathbb R^N$ be a ball with $N\ge2$, and
assume that \eqref{eq:range} holds. Then, for every $c>0$,
problem \eqref{eq:problem} admits infinitely many pairs of
nonradial sign-changing normalized solutions with unbounded
energies.
\end{corollary}

\begin{remark}
\textup{(i)}
In \cite[Remark~1.2(ii)]{Soave}, Soave asked whether
nonradial normalized solutions exist for every
prescribed mass in the cases $N=2$, $p\ge6$ and
$N=3$, $4\le p<6$.
Corollary~\ref{cor:nonradial} gives an affirmative
answer to this question.

\textup{(ii)}
In \cite[Remark~1.2(i)]{Soave}, Soave also raised
the question of whether every positive mass can
be attained when $N\ge3$ and $p\ge2^*$.
Wang and Yin \cite[Theorems~1.1 and~1.5]{WY}
gave a negative answer in the class of classical
radial solutions on the unit ball, showing that
their masses are uniformly bounded from above.
In contrast, at the Sobolev-critical exponent
$p=2^*$, Corollary~\ref{cor:nonradial} shows that
every positive mass is attained by infinitely many
pairs of nonradial sign-changing normalized solutions.
\end{remark}

Our second main result describes the asymptotic
behavior of a sequence of sign-changing normalized
solutions in terms of the Dirichlet spectrum of
$-\Delta$ on $\Omega$.
Let $0<\lambda_1<\lambda_2\le\cdots$ denote the
corresponding eigenvalues, counted with multiplicity.

\begin{theorem}\label{thm:asym}
Under the assumptions of Theorem~\ref{thm:exist}, for every
$c>0$, there exist an integer $k_0(c)\ge1$ and a sequence
of sign-changing normalized solutions
$\{(u_k,\omega_k)\}_{k\ge k_0(c)}$ of \eqref{eq:problem}
such that
\[
 0<\omega_k<\lambda_k,\qquad
 \frac{c\omega_k}{2}<J(u_k)\le\frac{c\lambda_k}{2}.
\]
Moreover, as $k\to+\infty$, we have
\begin{equation}\label{eq:asym}
 \omega_k\sim\lambda_k,\qquad
 J(u_k)\sim\frac{c\lambda_k}{2},\qquad
 m_c^-(u_k)\sim k,
\end{equation}
where $m_c^-(u_k)$ denotes the constrained Morse
index of $u_k$ (see Section~\ref{sec:verify}
for its definition).
\end{theorem}

We briefly explain the main ideas of the proofs. We establish
an abstract multiplicity theorem for constrained critical points
of even functionals on reflexive Banach spaces. Inspired by
\cite{Buffoni-2006} (see also \cite{HJ,DYZ}), we combine
Galerkin approximation with a power-type penalization of the
constraint. In the NLS setting, the penalized functional is
\[
 \Phi_{k,r}(u):=J(u)-\frac{c\lambda_k}{2r}
 \left(\frac{\|u\|_2^2}{c}\right)^r,
\qquad r\in\mathbb N,\quad r\ge2.
\]
At a nonzero critical point on a Galerkin space, the multiplier
associated with the penalty is
\[
 \nu_{k,r}(u):=\lambda_k
 \left(\frac{\|u\|_2^2}{c}\right)^{r-1}.
\]
The main difficulty is to recover the mass constraint as
$r\to+\infty$, without imposing any smallness condition on $c$.

The key point is to select critical points for which an energy
upper bound and an augmented Morse index lower bound hold
simultaneously. To this end, we establish a critical point
selection theorem for even functionals on finite-dimensional
unit spheres (see Proposition~\ref{prop:sphere}). By maximizing
the penalized functional along each ray, we reduce the problem
to the unit sphere. The nondegeneracy of the radial maximum
provides an additional negative direction, raising the lower
bound on the augmented Morse index from $k-1$ to $k$.
For related Morse index estimates, see
\cite{BL,Tanaka,BCJS,CJS-2024,WC24}. The energy bound yields
an upper bound on the multiplier. To obtain a lower bound,
we restrict the Hessian to directions preserving the mass to
first order, on which the rank-one term from the penalty
vanishes. Since this subspace has codimension one, the augmented
Morse index of the restricted quadratic form is at least $k-1$.  Combining the resulting index estimate with spectral
counting estimates, we show that, for every fixed
$c>0$ and $\theta\in(0,1)$, there exists an integer
$k_\theta(c)$ such that
\[
 \theta\lambda_k<\nu_{k,r}(u)\le\lambda_k
\]
for every $k\ge k_\theta(c)$, uniformly in the penalty
exponent $r\ge2$ and the Galerkin dimension $n\ge k$.
 Consequently,
\[
 \theta^{\frac{1}{r-1}}<\frac{\|u\|_2^2}{c}\le1,
\]
which ensures recovery of the mass as $r\to+\infty$. In contrast to the spectral-gap approach in \cite{GW},
our argument uses the asymptotic distribution of
the Dirichlet eigenvalues and does not require
quantitative lower bounds on individual spectral gaps.

For each fixed sufficiently large $k$, we first let the penalty
exponent tend to infinity on each Galerkin space and then let
the dimension tend to infinity. The compact embedding of
$H_0^1(\Omega)$ into $L^2(\Omega)$ preserves the mass, while
weak convergence of the nonlinear term suffices to pass to
the limit in the Galerkin equations. In particular, no strong
convergence in $L^{2^*}(\Omega)$ is needed in the Sobolev-critical
case. Since the multiplier of any one-signed solution is strictly
less than $\lambda_1$, the divergence of the multipliers ensures
that the solutions are sign-changing for sufficiently large $k$.

The first two asymptotic relations in \eqref{eq:asym} follow
from the abstract theorem. To establish the third, we use a
variant of Weyl's law for varying potentials and subspaces
(see Proposition~\ref{prop:weyl}).

In Section~\ref{sec:principle}, we establish the abstract
multiplicity theorem. Section~\ref{sec:verify} is devoted to
its application to \eqref{eq:problem} and the proofs of the
main results. The finite-dimensional critical point theorem
used in the abstract argument is proved in Appendix~\ref{app:sphere}.
Throughout the paper, $C_1,C_2,\ldots$ denote positive constants
that remain fixed within each argument unless otherwise specified.
For $1\le r<+\infty$, $\|\cdot\|_r$ denotes the usual norm in
$L^r(\Omega)$.

\section{An abstract multiplicity theorem}\label{sec:principle}
In this section, we establish an abstract multiplicity theorem
for constrained critical points of even functionals on a
reflexive Banach space.

Let $(X,\|\cdot\|_X)$ be a real reflexive Banach space,
and denote its continuous dual by $X^*$.
Let
\[
 X_1\subset X_2\subset\cdots\subset X
\]
be finite-dimensional subspaces such that
\[
 \dim X_n=n\quad\text{for every }n\ge1,
 \qquad
 \overline{\bigcup_{n\ge1}X_n}=X.
\]
Let $Q$ be a continuous symmetric bilinear form on $X$
and let $Y\subseteq X$ be a linear subspace.
We define the Morse index $m^-(Q,Y)$ and the augmented
Morse index $m^*(Q,Y)$ of $Q$ on $Y$ by
\[
\begin{aligned}
 m^-(Q,Y)
 &:=\sup\bigl\{\dim W: W\subseteq Y,\ Q[w,w]<0
 \text{ for every }w\in W\setminus\{0\}\bigr\},\\
 m^*(Q,Y)
 &:=\sup\bigl\{\dim W: W\subseteq Y,\ Q[w,w]\le0
 \text{ for every }w\in W\bigr\},
\end{aligned}
\]
where both suprema are taken over all finite-dimensional
linear subspaces $W$ of $Y$
(see also \cite[Definition~1.1]{CV17}).

Fix $s>1$. Let $A,M,F:X\to[0,+\infty)$ be even and
continuous, of class $C^2$ on $X\setminus\{0\}$,
with $A(0)=M(0)=F(0)=0$.
Define the energy functional $\Psi:X\to\mathbb R$ by
\[
 \Psi(u):=\frac{1}{s}A(u)-F(u).
\]
For each $c>0$, we consider the constraint set
\[
 \mathcal M_c:=\{u\in X:M(u)=c\}.
\]
For $u\in X\setminus\{0\}$, set
\[
 D(u):=\frac{1}{s}F'(u)[u]-F(u),
\]
where $F'(u)\in X^*$ denotes the Fr\'echet
derivative of $F$ at $u$.
We also set $D(0):=0$.

We impose the following assumptions.

\smallskip\noindent\textbf{(H1)} There exist $a>0$ and $C_1>0$ such that,
for every $u\in X\setminus\{0\}$ and $t>0$,
\[
 A(tu)=t^s A(u),\qquad M(tu)=t^s M(u),\qquad
 A(u)\ge a\|u\|_X^s,\qquad M(u)>0 .
\]
Moreover, for every $u\in X\setminus\{0\}$,
$0\le F'(u)[u]
 \le C_1D(u)$.
For each $v\ne0$, we assume that the function $t\mapsto t^{1-s}F'(tv)[v]$ is
nondecreasing on $(0,+\infty)$ and tends to zero as $t\downarrow0$.

\smallskip\noindent\textbf{(H2)} There exist positive comparison constants $\Lambda_1\le \Lambda_2\le\cdots$ such that
$\Lambda_k\to+\infty$ and $A(v)\le \Lambda_k M(v)$ for every $k\ge1$ and
$v\in X_k$.

\smallskip\noindent\textbf{(H3)} There exist finite, nonnegative,
nondecreasing functions $\mathcal N,G:[0,+\infty)\to[0,+\infty)$ with the
following property. For each $0<\eta<1$ there is a constant $C_2(\eta)>0$
such that, for every $n\ge1$, $u\in X_n\setminus\{0\}$ and $\omega\ge0$
satisfying $A(u)=F'(u)[u]+\omega M(u)$,
\begin{equation}\label{eq:abstractindex}
 m^*\!\left(\Psi''(u)-\frac{\omega}{s}M''(u),\,X_n\cap\ker M'(u)\right)
 \le \mathcal N\!\left(\frac{\omega}{1-\eta}\right)
       +C_2(\eta) G\!\left(D(u)\right).
\end{equation}
We further assume that, for every fixed $\tau\in(0,1)$ and $b>0$,
\begin{equation}\label{eq:abstractgrowth}
 \limsup\limits_{k\to+\infty}\frac{\mathcal N(\tau\Lambda_k)}{k}<1,
 \qquad
 \lim\limits_{k\to+\infty}\frac{G(b\Lambda_k)}{k}=0.
\end{equation}

\smallskip\noindent\textbf{(H4)} If $u_j\rightharpoonup u$ in $X$,
then $M(u_j)\to M(u)$. If $u\ne0$, we further assume that
$D(u)\le\liminf\limits_{j\to+\infty}D(u_j)$
and that there exists a subsequence along which,
for every $v\in\bigcup\limits_{n\ge1}X_n$, we have
\begin{equation}\label{eq:abstractweak}
 \Psi'(u_j)[v]\to \Psi'(u)[v],\qquad M'(u_j)[v]\to M'(u)[v].
\end{equation}

Assumptions \textup{(H1)--(H2)} provide the variational
structure needed for the finite-dimensional selection
of critical points.
The index estimate and growth conditions in
\textup{(H3)} yield a lower bound on the multiplier,
which allows us to recover the constraint $M(u)=c$.
Assumption \textup{(H4)} enables us to pass to the
weak limit in the Galerkin equations and retain
the energy upper bound.
In particular, the weak sequential lower semicontinuity
of $\Psi$ is not required.

Before stating our abstract multiplicity theorem, we observe that, by the homogeneity of $M$ in
\textup{(H1)},
\[
 M'(u)[u]=sM(u)>0
 \qquad\text{for every }u\in X\setminus\{0\}.
\]
Consequently, by the implicit function theorem, for every
$c>0$ and every $n\ge1$, $\mathcal M_c$ and
$X_n\cap\mathcal M_c$ are $C^2$ submanifolds of codimension
one in $X$ and $X_n$, respectively.

\begin{theorem}\label{thm:banach}
Assume \textup{(H1)--(H4)}. For each fixed $c>0$ and all sufficiently
large integers $k$, there exist $u_k\in X$ and $0<\omega_k\le \Lambda_k$
such that
\begin{equation}\label{eq:abstractsol}
 M(u_k)=c,\qquad
 \Psi'(u_k)=\frac{\omega_k}{s}M'(u_k),\qquad
 \Psi(u_k)=\frac{c\omega_k}{s}+D(u_k)
              \le\frac{c\Lambda_k}{s}.
\end{equation}
For fixed $c$, one has
\begin{equation}\label{eq:abstractlim}
 \frac{\omega_k}{\Lambda_k}\to1,\qquad
 \frac{s\Psi(u_k)}{c\Lambda_k}\to1,\qquad
 \frac{D(u_k)}{c\Lambda_k}\to0
\end{equation}
as $k\to+\infty$.
In particular, there are infinitely many distinct pairs $\{u,-u\}$ of
critical points of $\Psi|_{\mathcal M_c}$ with unbounded energies. If $D(u)>0$ for $u\ne0$,
then $\omega_k<\Lambda_k$.
\end{theorem}
Fix $c>0$. To prove Theorem~\ref{thm:banach}, we use a
Galerkin approximation scheme. More precisely, for each sufficiently large $k$ and each $n\ge k$,
we first construct a critical point $u_{n,k}$ of
$\Psi|_{X_n\cap\mathcal M_c}$. We then obtain a critical point $u_k$ of
$\Psi|_{\mathcal M_c}$ by passing to the weak limit
along a subsequence as $n\to+\infty$. The desired multiplicity then
follows from the asymptotic behavior of $u_k$ as $k\to+\infty$.

We employ the penalization method to solve the
finite-dimensional constrained problems.
For integers $k\ge1$ and $r\ge2$, consider the
penalized functional $\Phi_{k,r}:X\to\mathbb R$
defined by
\begin{equation}\label{eq:abstractpen}
 \Phi_{k,r}(z):=\Psi(z)-\frac{c\Lambda_k}{sr}
 \left(\frac{M(z)}{c}\right)^r.
\end{equation}
For each $n\ge k$, the following lemma provides a nonzero
critical point of $\Phi_{k,r}|_{X_n}$ with an upper bound
on its energy and a lower bound on its augmented Morse index.

\begin{lemma}\label{lem:galerkin-selection}
Assume \textup{(H1)--(H2)}. For every $c>0$ and all integers $n\ge k\ge1$,
$r\ge2$, there exists $z\in X_n\setminus\{0\}$ such that
\[
 (\Phi_{k,r}|_{X_n})'(z)=0,\qquad
 \Phi_{k,r}(z)\le\frac{r-1}{sr}c\Lambda_k,\qquad
 m^*(\Phi_{k,r}''(z),X_n)\ge k .
\]
\end{lemma}
\begin{proof}
We first verify the assumptions of Lemma~\ref{lem:radial}
with $V=X_n$, $Y=X_k$ and $\Phi=\Phi_{k,r}|_{X_n}$.
Fix an inner product on $X_n$. Since $n\ge k$, we get
$X_k\subseteq X_n$ and $\dim X_k=k$. By the regularity assumptions on $A$, $M$ and $F$,
the restriction $\Phi_{k,r}|_{X_n}$ is even and
continuous on $X_n$ and belongs to
$C^2(X_n\setminus\{0\})$.
Fix $v\in X_n\setminus\{0\}$. By \textup{(H1)}, for $t>0$ we have
\[
 \frac{d}{dt}\Phi_{k,r}(tv)
 =t^{s-1}A(v)-F'(tv)[v]
  -\Lambda_k M(v)\left(\frac{M(v)}{c}\right)^{r-1}t^{sr-1}.
\]
Set
\[
\begin{aligned}
 h_v(t)
 &:=
 t^{1-s}\frac{d}{dt}\Phi_{k,r}(tv)\\
 &=A(v)-t^{1-s}F'(tv)[v]-\Lambda_k M(v)
 \left(\frac{M(v)}{c}\right)^{r-1}
 t^{s(r-1)}.
\end{aligned}
\]
By \textup{(H1)}, it follows that
\[
 \lim\limits_{t\downarrow0}h_v(t)=A(v)>0,
 \qquad
 \lim\limits_{t\to+\infty}h_v(t)=-\infty.
\]
Moreover, since $t\mapsto t^{1-s}F'(tv)[v]$ is nondecreasing, we obtain
 \[h_v'(t)
 \le -s(r-1)\Lambda_k M(v)
      \left(\frac{M(v)}{c}\right)^{r-1}t^{s(r-1)-1}<0.
\]
Hence there exists a unique $t_v>0$ such that $h_v(t_v)=0$.
Since $\frac{d}{dt}\Phi_{k,r}(tv)=t^{s-1}h_v(t)$, we conclude that
$t_v$ is the unique critical point of $t\mapsto\Phi_{k,r}(tv)$ on
$(0,+\infty)$ and
\[
 \Phi_{k,r}(t_v v)=\max_{t>0}\Phi_{k,r}(tv),\qquad
 \Phi_{k,r}''(t_v v)[v,v]=t_v^{s-1}h_v'(t_v)<0.
\]
Thus all the assumptions of Lemma~\ref{lem:radial} are satisfied.
Consequently, there exists $z\in X_n\setminus\{0\}$ such that
\[
 (\Phi_{k,r}|_{X_n})'(z)=0,\qquad
 \Phi_{k,r}(z)\le\sup_{w\in X_k}\Phi_{k,r}(w),\qquad
 m^*(\Phi_{k,r}''(z),X_n)\ge k.
\]

It remains to estimate $\sup\limits_{w\in X_k}\Phi_{k,r}(w)$.
For every $w\in X_k$, using \textup{(H2)} and $F(w)\ge0$,
we obtain
\[
 \Phi_{k,r}(w)
 \le \frac{c\Lambda_k}{s}
     \left[\frac{M(w)}{c}
           -\frac{1}{r}\left(\frac{M(w)}{c}\right)^r\right].
\]
Hence
\[
 \Phi_{k,r}(z)
 \le\sup_{w\in X_k}\Phi_{k,r}(w)
 \le\frac{c\Lambda_k}{s}
    \max_{t\ge0}\left(t-\frac{t^r}{r}\right)
 =\frac{r-1}{sr}c\Lambda_k.
\]
\end{proof}

By \eqref{eq:abstractpen}, the critical point $z$ obtained
in Lemma~\ref{lem:galerkin-selection} satisfies
\begin{equation}\label{eq:abstractgal}
 \Psi'(z)[v]=\frac{\nu_{k,r}(z)}{s}M'(z)[v]
 \qquad\text{for every }v\in X_n,
\end{equation}
where
\[
 \nu_{k,r}(z):=\Lambda_k
 \left(\frac{M(z)}{c}\right)^{r-1},
 \qquad z\in X.
\]
However, $z$ need not satisfy the constraint $M(z)=c$.
To recover this constraint as $r\to+\infty$, we next
derive estimates for $\nu_{k,r}(z)$ and $M(z)$ that are
uniform in $n\ge k$ and $r\ge2$.

\begin{lemma}\label{prop:abstractpoint}
Assume \textup{(H1)--(H3)} and fix $c>0$.
Let $n$, $k$ and $r$ be integers with $n\ge k\ge1$ and $r\ge2$.
Suppose that $z\in X_n\setminus\{0\}$ satisfies
\begin{equation}\label{eq:abstractdata}
 \Phi_{k,r}'(z)[z]=0,\qquad
 \Phi_{k,r}(z)\le\frac{r-1}{sr}c\Lambda_k,\qquad
 m^*(\Phi_{k,r}''(z),X_n)\ge k.
\end{equation}
Then we have
\begin{equation}\label{eq:abstractupper}
 \frac{sr}{r-1}D(z)+\nu_{k,r}(z)M(z)\le c\Lambda_k,\qquad
 \Psi(z)\le\frac{c\Lambda_k}{s}-\frac{D(z)}{r-1}.
\end{equation}
Moreover, for every $\eta\in(0,1)$,
\begin{equation}\label{eq:abstractpointcount}
 k-1\le\mathcal N\!\left(\frac{\nu_{k,r}(z)}{1-\eta}\right)
 +C_2(\eta) G\!\left(\frac{c\Lambda_k}{s}\right).
\end{equation}
Furthermore, for every $\theta\in(0,1)$, there exists an integer
$k_\theta(c)$, independent of $n$, $r$ and $z$, such that
\begin{equation}\label{eq:abstractsqueeze}
 \theta\Lambda_k<\nu_{k,r}(z)\le\Lambda_k,\qquad
 0\le1-\frac{M(z)}{c}\le\frac{-\log\theta}{r-1}
\end{equation}
whenever $k\ge k_\theta(c)$.
\end{lemma}

\begin{proof}
By the homogeneity of $A$ and $M$, it follows that
$A'(z)[z]=sA(z)$ and $M'(z)[z]=sM(z)$. Thus, using
$\Phi_{k,r}'(z)[z]=0$, we obtain
\begin{equation}\label{eq:abstractenergy}
 A(z)=F'(z)[z]+\nu_{k,r}(z)M(z).
\end{equation}
By \eqref{eq:abstractenergy} and the definitions of
$\Psi$, $D$ and $\Phi_{k,r}$, it follows that
\[
 \Psi(z)=D(z)+\frac{\nu_{k,r}(z)M(z)}{s},\qquad
 \Phi_{k,r}(z)=D(z)+\frac{r-1}{sr}\nu_{k,r}(z)M(z).
\]
Combining these identities with \eqref{eq:abstractdata}, we deduce
\[
 s\Psi(z)+\frac{s}{r-1}D(z)
 =
 \frac{sr}{r-1}D(z)+\nu_{k,r}(z)M(z)
 =
 \frac{sr}{r-1}\Phi_{k,r}(z)
 \le c\Lambda_k,
\]
which proves \eqref{eq:abstractupper}.

Since $D(z)\ge0$ by \textup{(H1)}, it follows from \eqref{eq:abstractupper} that
\[
 0\le D(z)\le\frac{c\Lambda_k}{s},\qquad
 \nu_{k,r}(z)M(z)
 =c\Lambda_k\left(\frac{M(z)}{c}\right)^r
 \le c\Lambda_k.
\]
Hence $0<M(z)\le c$ and $0<\nu_{k,r}(z)\le\Lambda_k$.
Moreover, by \textup{(H1)} and \eqref{eq:abstractenergy}, we obtain
\begin{equation}\label{eq:boundX}
 a\|z\|_X^s
 \le A(z)
 \le C_1D(z)+\nu_{k,r}(z)M(z)
 \le\left(1+\frac{C_1}{s}\right)c\Lambda_k.
\end{equation}

We next prove \eqref{eq:abstractpointcount}.
Differentiating \eqref{eq:abstractpen} twice, we obtain for every
$v\in X_n$,
\[
 \Phi_{k,r}''(z)[v,v]
 =
 \left(\Psi''(z)-\frac{\nu_{k,r}(z)}{s}M''(z)\right)[v,v]
 -\frac{(r-1)\nu_{k,r}(z)}{sM(z)}
 \bigl(M'(z)[v]\bigr)^2.
\]
By \eqref{eq:abstractdata} and the definition of $m^*$, there exists
a subspace $W\subseteq X_n$ of dimension $k$ such that
$\Phi_{k,r}''(z)[v,v]\le0$ for every $v\in W$.
Since $M'(z)|_W:W\to\mathbb R$ is linear, it follows that
\[
 \dim(W\cap\ker M'(z))
 =\dim W-\operatorname{rank}(M'(z)|_W)
 \ge k-1.
\]
For every $v\in W\cap\ker M'(z)$, the rank-one
term vanishes, and hence
\[
 \left(\Psi''(z)-\frac{\nu_{k,r}(z)}{s}M''(z)\right)[v,v]
 =\Phi_{k,r}''(z)[v,v]\le0.
\]
Consequently,
\[
 m^*\!\left(\Psi''(z)-\frac{\nu_{k,r}(z)}{s}M''(z),
 X_n\cap\ker M'(z)\right)\ge k-1.
\]
From \eqref{eq:abstractenergy} and
$\nu_{k,r}(z)>0$, we may apply \eqref{eq:abstractindex} with
$u=z$ and $\omega=\nu_{k,r}(z)$. Thus, for every $\eta\in(0,1)$, using the monotonicity of $G$
and $D(z)\le\frac{c\Lambda_k}{s}$, 
we have
\[
\begin{aligned}
 k-1
 &\le m^*\!\left(\Psi''(z)-\frac{\nu_{k,r}(z)}{s}M''(z),
 X_n\cap\ker M'(z)\right)\\
 &\le\mathcal N\!\left(\frac{\nu_{k,r}(z)}{1-\eta}\right)
 +C_2(\eta) G(D(z))\\
 &\le\mathcal N\!\left(\frac{\nu_{k,r}(z)}{1-\eta}\right)
 +C_2(\eta) G\!\left(\frac{c\Lambda_k}{s}\right).
\end{aligned}
\]

Finally, we prove \eqref{eq:abstractsqueeze}.
Fix $\theta\in(0,1)$ and choose $\eta\in(0,1-\theta)$ depending only on $\theta$.
Since $0<\frac{\theta}{1-\eta}<1$, it follows from
\eqref{eq:abstractgrowth} that
\[
 \limsup\limits_{k\to+\infty}
 \frac{
 \mathcal N\!\left(\frac{\theta\Lambda_k}{1-\eta}\right)
 +C_2(\eta) G\!\left(\frac{c\Lambda_k}{s}\right)+1
 }{k}
 =
 \limsup\limits_{k\to+\infty}
 \frac{\mathcal N\!\left(\frac{\theta\Lambda_k}{1-\eta}\right)}{k}
 <1.
\]
Hence there exists an integer $k_\theta(c)$, independent of
$n$, $r$ and $z$, such that
\[
 \mathcal N\!\left(\frac{\theta\Lambda_k}{1-\eta}\right)
 +C_2(\eta) G\!\left(\frac{c\Lambda_k}{s}\right)<k-1
\]
for every $k\ge k_\theta(c)$.
Comparing this inequality with
\eqref{eq:abstractpointcount} and using the monotonicity of
$\mathcal N$, we conclude that
$\theta\Lambda_k<\nu_{k,r}(z)\le\Lambda_k$.

The definition of $\nu_{k,r}(z)$ gives
\[
 \frac{M(z)}{c}
 =\left(\frac{\nu_{k,r}(z)}{\Lambda_k}\right)^{\frac{1}{r-1}}.
\]
By the elementary inequality $1-x\le-\log x$ for $x>0$,
we obtain
\[
 0\le1-\frac{M(z)}{c}
 \le-\log\frac{M(z)}{c}
 =-\frac{1}{r-1}\log\frac{\nu_{k,r}(z)}{\Lambda_k}
 \le\frac{-\log\theta}{r-1}.
\]
This completes the proof.
\end{proof}

In view of \eqref{eq:abstractsqueeze}, for each sufficiently
large $k$ and each fixed $n\ge k$, we can recover the
constraint $M(u)=c$ by letting $r\to+\infty$.

\begin{proposition}\label{prop:finite}
Assume \textup{(H1)--(H3)} and fix $c>0$.
There exists a family
$\{(u_{n,k},\omega_{n,k})\}_{n\ge k\ge k_{\frac{1}{2}}(c)}$
such that, for every admissible pair $(n,k)$,
$u_{n,k}$ is a critical point of
$\Psi|_{X_n\cap\mathcal M_c}$ with
$\omega_{n,k}\in\left[\frac{\Lambda_k}{2},\Lambda_k\right]$
and
\begin{equation}\label{eq:finiteEL}
 \Psi'(u_{n,k})[v]
 =\frac{\omega_{n,k}}{s}M'(u_{n,k})[v]
 \qquad\text{for every }v\in X_n.
\end{equation}
Moreover,
\begin{equation}\label{eq:finiteenergy}
 \Psi(u_{n,k})
 =\frac{c\omega_{n,k}}{s}+D(u_{n,k})
 \le\frac{c\Lambda_k}{s},
\end{equation}
\begin{equation}\label{eq:finitebound}
 a\|u_{n,k}\|_X^s
 \le\left(1+\frac{C_1}{s}\right)c\Lambda_k.
\end{equation}
Furthermore, for every $\theta\in(0,1)$, 
\begin{equation}\label{eq:finitefrequency}
 \theta\Lambda_k\le\omega_{n,k}\le\Lambda_k
\end{equation}
for all $n\ge k\ge
\max\{k_{\frac{1}{2}}(c),k_\theta(c)\}$.
\end{proposition}

\begin{proof}
Fix an integer $k\ge k_{\frac{1}{2}}(c)$ and let $n\ge k$.
For each integer $r\ge2$, let $z_r\in X_n\setminus\{0\}$
be a critical point of $\Phi_{k,r}|_{X_n}$ given by
Lemma~\ref{lem:galerkin-selection} and set
$\nu_r:=\nu_{k,r}(z_r)$.
By Lemma~\ref{prop:abstractpoint} with $\theta=\frac{1}{2}$,
we get
\[
 \frac{\Lambda_k}{2}<\nu_r\le\Lambda_k,\qquad
 0\le1-\frac{M(z_r)}{c}\le\frac{\log 2}{r-1}.
\]
In particular, $M(z_r)\to c$ as $r\to+\infty$.
Moreover, by \eqref{eq:boundX}, we obtain
\[
 a\|z_r\|_X^s
 \le\left(1+\frac{C_1}{s}\right)c\Lambda_k.
\]
By finite-dimensional compactness, we may pass to
a subsequence such that
\[
 z_r\to u_{n,k}\quad\text{in }X_n,\qquad
 \nu_r\to\omega_{n,k}
 \in\left[\frac{\Lambda_k}{2},\Lambda_k\right].
\]
The continuity of $M$ yields
$M(u_{n,k})=\lim\limits_{r\to+\infty}M(z_r)=c$,
so $u_{n,k}\in X_n\cap\mathcal M_c$. Furthermore,
\[
 a\|u_{n,k}\|_X^s
 \le\left(1+\frac{C_1}{s}\right)c\Lambda_k,
\]
which proves \eqref{eq:finitebound}.

Passing to the limit in \eqref{eq:abstractgal}, we obtain
\[
 \Psi'(u_{n,k})[v]
 =\lim\limits_{r\to+\infty}\Psi'(z_r)[v]
 =\lim\limits_{r\to+\infty}\frac{\nu_r}{s}M'(z_r)[v]
 =\frac{\omega_{n,k}}{s}M'(u_{n,k})[v]
\]
for every $v\in X_n$. This proves \eqref{eq:finiteEL}. Since $M'(u_{n,k})[u_{n,k}]=sc>0$, we conclude that
$u_{n,k}$ is a critical point of
$\Psi|_{X_n\cap\mathcal M_c}$.
Taking $v=u_{n,k}$ in \eqref{eq:finiteEL} and using
the homogeneity of $A$ and $M$, we derive
\[
 A(u_{n,k})-F'(u_{n,k})[u_{n,k}]
 =c\omega_{n,k}.
\]
Thus, by the definition of $D$ and \eqref{eq:abstractupper},
we have
\[
 \Psi(u_{n,k})
 =\frac{c\omega_{n,k}}{s}+D(u_{n,k})
 =\lim\limits_{r\to+\infty}\Psi(z_r)
 \le\frac{c\Lambda_k}{s},
\]
which yields \eqref{eq:finiteenergy}.
For every $\theta\in(0,1)$, it follows
from \eqref{eq:abstractsqueeze} that
$\theta\Lambda_k<\nu_r\le\Lambda_k$
whenever $n\ge k\ge
\max\{k_{\frac{1}{2}}(c),k_\theta(c)\}$.
Letting $r\to+\infty$, we obtain \eqref{eq:finitefrequency}.
This completes the proof.
\end{proof}

The augmented Morse index estimate for the penalized
critical points is used to derive the lower bound
on the multiplier. To prove Theorem~\ref{thm:banach},
we now let $n\to+\infty$, keeping $k$ fixed.
The uniform a priori estimates and \textup{(H4)}
allow us to preserve the constraint and pass to
the limit in the Galerkin equations. 

\begin{proof}[Proof of Theorem~\ref{thm:banach}]
Fix $c>0$ and an integer $k\ge k_{\frac{1}{2}}(c)$.
For each $n\ge k$, let $(u_{n,k},\omega_{n,k})$ be given by
Proposition~\ref{prop:finite}. By \eqref{eq:finitebound} and
the reflexivity of $X$, 
we may pass to a subsequence such that
\[
 u_{n,k}\rightharpoonup u_k\quad\text{in }X,\qquad
 \omega_{n,k}\to\omega_k
 \in\left[\frac{\Lambda_k}{2},\Lambda_k\right]
 \quad\text{as }n\to+\infty.
\]
Since $u_{n,k}\in\mathcal M_c$, it follows from \textup{(H4)} that
$M(u_k)=\lim\limits_{n\to+\infty}M(u_{n,k})=c$.
In particular, $u_k\ne0$.

By \textup{(H4)}, we may pass to a further subsequence
along which \eqref{eq:abstractweak} holds.
Fix $v\in\bigcup\limits_{m\ge1}X_m$.  
Since the subspaces $X_n$ are nested, $v\in X_n$
for all sufficiently large $n$.
It follows from \eqref{eq:finiteEL} that
\[
 \Psi'(u_k)[v]
 =\lim\limits_{n\to+\infty}\Psi'(u_{n,k})[v]
 =\lim\limits_{n\to+\infty}\frac{\omega_{n,k}}{s}M'(u_{n,k})[v]
 =\frac{\omega_k}{s}M'(u_k)[v].
\]
By the density of $\bigcup\limits_{m\ge1}X_m$ in $X$, we conclude that
\begin{equation}\label{eq:abstractEL}
 \Psi'(u_k)=\frac{\omega_k}{s}M'(u_k)
 \quad\text{in }X^*.
\end{equation}
Thus $u_k$ is a critical point of
$\Psi|_{\mathcal M_c}$.

Evaluating \eqref{eq:abstractEL} at $u_k$ and using
the $s$-homogeneity of $A$ and $M$, we obtain
\[
 A(u_k)=F'(u_k)[u_k]+c\omega_k.
\]
Consequently, by \textup{(H4)} and \eqref{eq:finiteenergy},
we have
\[
 \Psi(u_k)
 =\frac{c\omega_k}{s}+D(u_k)
 \le\liminf\limits_{n\to+\infty}
 \left(\frac{c\omega_{n,k}}{s}+D(u_{n,k})\right)
 =\liminf\limits_{n\to+\infty}\Psi(u_{n,k})
 \le\frac{c\Lambda_k}{s}.
\]
This proves \eqref{eq:abstractsol}. Moreover, if $D(u)>0$
for every $u\in X\setminus\{0\}$, then $\omega_k<\Lambda_k$.

It remains to determine the asymptotic behavior of the
critical points obtained above as $k\to+\infty$. Fix $\theta\in(0,1)$.
For every $k\ge\max\{k_{\frac{1}{2}}(c),k_\theta(c)\}$,
letting $n\to+\infty$ in \eqref{eq:finitefrequency}, we obtain
$\theta\Lambda_k\le\omega_k\le\Lambda_k$.
As $\theta\in(0,1)$ is arbitrary, it follows that
$\lim\limits_{k\to+\infty}\frac{\omega_k}{\Lambda_k}=1$.
Moreover, by \textup{(H1)}, $D(u_k)\ge0$, and
\eqref{eq:abstractsol} yields
\[
 \frac{\omega_k}{\Lambda_k}
 \le\frac{s\Psi(u_k)}{c\Lambda_k}\le1,\qquad
 0\le\frac{D(u_k)}{c\Lambda_k}
 \le\frac{1}{s}\left(1-\frac{\omega_k}{\Lambda_k}\right).
\]
Thus,
\[
 \lim\limits_{k\to+\infty}\frac{s\Psi(u_k)}{c\Lambda_k}=1,
 \qquad
 \lim\limits_{k\to+\infty}\frac{D(u_k)}{c\Lambda_k}=0.
\]

Finally, since $\Lambda_k\to+\infty$ as $k\to+\infty$,
it follows from \eqref{eq:abstractlim} that
$\Psi(u_k)\to+\infty$. By the evenness of $\Psi$
and $M$, we conclude that $\Psi|_{\mathcal M_c}$
admits infinitely many distinct pairs of critical points
with unbounded energy.
\end{proof}

\begin{remark}\label{rem:abstractgrowth}
In the proof of Theorem~\ref{thm:banach}, the first condition in
\eqref{eq:abstractgrowth} is required for every $\tau\in(0,1)$
only to establish the asymptotic estimates in
\eqref{eq:abstractlim}.
If we only seek infinitely many distinct pairs of critical points
of $\Psi|_{\mathcal M_c}$ with unbounded energies, we may weaken \textup{(H3)}
by requiring the first condition in \eqref{eq:abstractgrowth}
to hold for some $\tau_0\in(0,1)$, keeping all the other
assumptions unchanged.

Indeed, fix $\eta\in(0,1)$ and take $\theta:=(1-\eta)\tau_0$.
Since $\frac{\theta}{1-\eta}=\tau_0$, arguing as in the proof of
Lemma~\ref{prop:abstractpoint}, we deduce from
\eqref{eq:abstractpointcount} that
\[
 \theta\Lambda_k<\nu_{k,r}(z)\le\Lambda_k,\qquad
 0\le1-\frac{M(z)}{c}\le\frac{-\log\theta}{r-1}
\]
for all sufficiently large $k$, uniformly in $n$, $r$ and $z$
satisfying \eqref{eq:abstractdata}.
Proceeding as in the proofs of Proposition~\ref{prop:finite}
and Theorem~\ref{thm:banach}, with $\theta$ in place of
$\frac{1}{2}$, we obtain a critical point $u_k$ of
$\Psi|_{\mathcal M_c}$ such that
\[
 \Psi(u_k)\ge\frac{c\omega_k}{s}
 \ge\frac{c\theta\Lambda_k}{s}\to+\infty
 \qquad\text{as }k\to+\infty.
\]
\end{remark}

\begin{remark}\label{rem:banach}
\noindent\textup{(i)} We require the functionals to be twice continuously
differentiable only away from the origin.
 Indeed, if $s=2$ and $A$ were twice
Fr\'echet differentiable at the origin, then by homogeneity
we would have $A(u)=\frac{1}{2}A''(0)[u,u]$ for every $u\in X$.
It follows from \textup{(H1)} that $\sqrt{A(\cdot)}$ would define
a Hilbert norm equivalent to $\|\cdot\|_X$.

\smallskip
\noindent\textup{(ii)} For a nonquadratic functional $A$, the
Hessian $A''(u)$ may be degenerate even for $u\ne0$.
In applying Theorem~\ref{thm:banach} to problems in general
Banach spaces, one needs to verify the uniform index estimate
\eqref{eq:abstractindex} for the corresponding linearized form
and the convergence properties in \textup{(H4)}.
\end{remark}

\section{Proofs of the main results}
\label{sec:verify}
In this section, we apply Theorem~\ref{thm:banach} to obtain
sign-changing normalized solutions of \eqref{eq:problem}
and study the asymptotic behavior of their constrained Morse
indices.

Let $X:=H_0^1(\Omega)$ with $\|u\|_X:=\|\nabla u\|_2$.
For $u,v\in X$, we write
\[
 (u,v)_X:=\int_\Omega\nabla u\cdot\nabla v\,dx,\qquad
 (u,v)_2:=\int_\Omega uv\,dx.
\]
Let $\{\varphi_i\}_{i\ge1}$ be an orthonormal basis of
$L^2(\Omega)$ consisting of real Dirichlet eigenfunctions
of $-\Delta$ corresponding to the eigenvalues
$0<\lambda_1<\lambda_2\le\cdots$, counted with multiplicity.
We choose $\varphi_1>0$ in $\Omega$ and set
\[
 H_n:=\operatorname{span}\{\varphi_1,\ldots,\varphi_n\},
 \qquad n\ge1.
\]
Then $\overline{\bigcup\limits_{n\ge1}H_n}=X$.

In the notation of Section~\ref{sec:principle}, we take
$s=2$, $X_n=H_n$ and $\Lambda_k=\lambda_k$, and set
\begin{equation*}
 A(u):=\|\nabla u\|_2^2,\qquad
 M(u):=\|u\|_2^2,\qquad
 F(u):=\frac{1}{p}\|u\|_p^p.
\end{equation*}
Then
\[
 \Psi=J,\qquad
 \mathcal M_c=\mathcal S_c,\qquad
 D(u)=\frac{p-2}{2p}\|u\|_p^p.
\]

Let $1<q<+\infty$ and assume that $q\ge\frac{N}{2}$ if $N\ge3$.
For $\omega\in\mathbb R$ and $0\le V\in L^q(\Omega)$,
define the quadratic form $Q_{\omega,V}$ on $X$ by
\[
 Q_{\omega,V}(v):=\|\nabla v\|_2^2-\omega\|v\|_2^2
 -\int_\Omega Vv^2\,dx.
\]
By H\"older's inequality and the Sobolev embedding,
$Q_{\omega,V}$ is continuous on $X$.
When computing $m^-$ and $m^*$, we identify a quadratic
form with its associated symmetric bilinear form.
Moreover, we denote by
\[
 N_\Omega(t):=\#\{i\ge1:\lambda_i\le t\},
 \qquad t\ge0
\]
the counting function of the Dirichlet eigenvalues of
$-\Delta$ on $\Omega$.

The following estimate on the augmented Morse index of
$Q_{\omega,V}$ will be used both to verify \textup{(H3)}
and to prove Proposition~\ref{prop:weyl}.

\begin{lemma}\label{lem:count}
There exists a constant $C_3>0$, depending only
on $\Omega$, $N$ and $q$, such that for every $\omega\ge0$,
$0\le V\in L^q(\Omega)$ and $\eta\in(0,1)$, we have
\begin{equation}\label{eq:indexupper}
 m^*(Q_{\omega,V},X)
 \le N_\Omega\!\left(\frac{\omega}{1-\eta}\right)
 +C_3\eta^{-\frac{N}{2}}\|V\|_q^{\frac{N}{2}}.
\end{equation}
\end{lemma}
\begin{proof}
Fix $\eta\in(0,1)$. We first prove that
\begin{equation}\label{eq:indexdecomposition}
 m^*(Q_{\omega,V},X)
 \le N_\Omega\!\left(\frac{\omega}{1-\eta}\right)
 +m^-\!\left(Q_{0,\frac{V}{\eta}},X\right).
\end{equation}
Let $W\subset X$ be a finite-dimensional subspace such that
$Q_{\omega,V}(v)\le0$ for every $v\in W$. Set
\[
 W_0:=\left\{v\in W:(v,\varphi_i)_2=0
 \text{ for every }i\text{ such that }
 \lambda_i\le\frac{\omega}{1-\eta}\right\}.
\]
Clearly,
\[
 \dim W_0\ge\dim W-N_\Omega\!\left(\frac{\omega}{1-\eta}\right).
\]
For every $v\in W_0\setminus\{0\}$, we have
$(1-\eta)\|\nabla v\|_2^2>\omega\|v\|_2^2$.
Consequently, 
\[
 0\ge Q_{\omega,V}(v)
 >\eta\|\nabla v\|_2^2-\int_\Omega Vv^2\,dx
 =\eta Q_{0,\frac{V}{\eta}}(v).
\]
Since $\eta>0$, we deduce that $Q_{0,\frac{V}{\eta}}$
is negative definite on $W_0$.
Thus, by the definition of $m^-$, we obtain
\[
 \dim W-N_\Omega\!\left(\frac{\omega}{1-\eta}\right)
 \le\dim W_0
 \le m^-\!\left(Q_{0,\frac{V}{\eta}},X\right).
\]
Hence \eqref{eq:indexdecomposition} follows from the definition
of $m^*$.

Since $\frac{V}{\eta}\in L^q(\Omega)$ and
$\left\|\frac{V}{\eta}\right\|_q=\frac{1}{\eta}\|V\|_q$,
in view of \eqref{eq:indexdecomposition}, it suffices to prove
that for every $0\le V\in L^q(\Omega)$,
\begin{equation}\label{eq:potentialbound}
 m^-(Q_{0,V},X)
 \le C_3\|V\|_q^{\frac{N}{2}}.
\end{equation}
For $N\ge3$, we extend $V$ and the functions in
$H_0^1(\Omega)$ by zero outside $\Omega$.
Since zero extension preserves the quadratic form,
the Cwikel--Lieb--Rozenblum inequality \cite{Frank},
together with H\"older's inequality, yields
\[
 m^-(Q_{0,V},X)
 \le C_4\int_\Omega V^{\frac{N}{2}}\,dx
 \le C_3\|V\|_q^{\frac{N}{2}},
\]
where $C_4>0$ depends only on $N$.
Here we have used the assumption that $q\ge\frac{N}{2}$.

For $N=2$, following \cite{FL}, we set
\[
 \|V\|_{\mathcal B,\Omega}
 :=\sup\left\{
 \left|\int_\Omega Vf\,dx\right|:
 \int_\Omega(e^{|f|}-1-|f|)\,dx\le|\Omega|
 \right\},
\]
where the supremum is taken over measurable functions
$f$ on $\Omega$ satisfying the integral condition.
Since $q>1$, there exists a constant $C_5>0$,
depending only on $q$, such that
$t^{\frac{q}{q-1}}\le C_5(e^t-t)$ for every $t\ge0$.
For any such $f$, we have
$\int_\Omega(e^{|f|}-|f|)\,dx\le2|\Omega|$.
By H\"older's inequality, we obtain
\[
\begin{aligned}
 \left|\int_\Omega Vf\,dx\right|
 &\le\|V\|_q\|f\|_{\frac{q}{q-1}}\\
 &\le\|V\|_q
 \left(C_5\int_\Omega(e^{|f|}-|f|)\,dx
 \right)^{\frac{q-1}{q}}\\
 &\le(2C_5|\Omega|)^{\frac{q-1}{q}}\|V\|_q.
\end{aligned}
\]
Hence $\|V\|_{\mathcal B,\Omega}\le C_6\|V\|_q$,
where $C_6>0$ depends only on $\Omega$ and $q$. Applying \cite[Theorem~1.1]{FL} to the Dirichlet
Schr\"odinger operator $-\Delta-V$ on $\Omega$,
we obtain
\[
 m^-(Q_{0,V},X)
 \le C_7\|V\|_{\mathcal B,\Omega}
 \le C_7 C_6\|V\|_q,
\]
where $C_7>0$ is an absolute constant.

For $N=1$, write $\Omega=(a,b)$. If $\|V\|_1=0$, then
$m^-(Q_{0,V},X)=0$. Suppose that $\|V\|_1>0$.
We seek a partition into subintervals on which
the potential term can be absorbed by the Dirichlet
integral for functions vanishing at the partition
points. Choose a positive integer $m$ such that
\[
 m-1\le\sqrt{|\Omega|\|V\|_1}<m.
\]
Since the function
\[
 x\mapsto\frac{x-a}{|\Omega|}
 +\frac{1}{\|V\|_1}\int_a^x V(t)\,dt
\]
is continuous and strictly increasing on $[a,b]$ with range
$[0,2]$, we can choose $a=x_0<x_1<\cdots<x_m=b$ such that
for every $i=0,\ldots,m$,
\[
 \frac{x_i-a}{|\Omega|}
 +\frac{1}{\|V\|_1}\int_a^{x_i}V(t)\,dt
 =\frac{2i}{m}.
\]
For $i=1,\ldots,m$, let $I_i:=(x_{i-1},x_i)$.
By the arithmetic--geometric mean inequality and the choice
of $x_{i-1}$ and $x_i$, we have
\[
 2\left(\frac{|I_i|}{|\Omega|\|V\|_1}
 \int_{I_i}V\,dx\right)^{\frac{1}{2}}
 \le\frac{|I_i|}{|\Omega|}
 +\frac{1}{\|V\|_1}\int_{I_i}V\,dx
 =\frac{2}{m},
\]
which implies
\[
 |I_i|\int_{I_i}V\,dx
 \le\frac{|\Omega|\|V\|_1}{m^2}<1.
\]

Using the continuous representatives of functions
in $X=H_0^1(a,b)$, we define
\[
 Y:=\{v\in X:v(x_i)=0,\ i=1,\ldots,m-1\}.
\]
For every $v\in Y$ and $x\in I_i$, by the
Cauchy--Schwarz inequality, we get
\[
 |v(x)|^2
 =\left|\int_{x_{i-1}}^x v'(t)\,dt\right|^2
 \le |I_i|\int_{I_i}|v'|^2\,dx.
\]
Consequently,
\[
 \int_{I_i}Vv^2\,dx
 \le |I_i|\int_{I_i}V\,dx\int_{I_i}|v'|^2\,dx
 \le\frac{|\Omega|\|V\|_1}{m^2}\int_{I_i}|v'|^2\,dx.
\]
Summing over $i=1,\ldots,m$, we deduce that for every
$v\in Y\setminus\{0\}$,
\[
 Q_{0,V}(v)
 \ge\left(1-\frac{|\Omega|\|V\|_1}{m^2}\right)
 \|v'\|_2^2>0.
\]
Since $Y$ has codimension at most $m-1$ in $X$, using
H\"older's inequality, we conclude that
\[
 m^-(Q_{0,V},X)
 \le m-1
 \le\sqrt{|\Omega|\|V\|_1}
 \le|\Omega|^{1-\frac{1}{2q}}\|V\|_q^{\frac{1}{2}}.
\]

Finally, by \eqref{eq:indexdecomposition} and
\eqref{eq:potentialbound} with $\frac{V}{\eta}$ in place of $V$,
we obtain
\[
 m^*(Q_{\omega,V},X)
 \le N_\Omega\!\left(\frac{\omega}{1-\eta}\right)
 +m^-\!\left(Q_{0,\frac{V}{\eta}},X\right)
 \le N_\Omega\!\left(\frac{\omega}{1-\eta}\right)
 +C_3\eta^{-\frac{N}{2}}\|V\|_q^{\frac{N}{2}}.
\]
\end{proof}

\begin{proof}[Proof of Theorem~\ref{thm:exist}]
Fix $c>0$. We first verify the assumptions of
Theorem~\ref{thm:banach}.

By the Sobolev embedding and H\"older's inequality, we have
$F\in C^2(X)$ and, for every $u,v,w\in X$,
\[
 F'(u)[v]=\int_\Omega |u|^{p-2}uv\,dx,\qquad
 F''(u)[v,w]=(p-1)\int_\Omega |u|^{p-2}vw\,dx.
\]
Consequently, for every \(u\ne0\) and \(t>0\),
\[
 F'(u)[u]=\|u\|_p^p=\frac{2p}{p-2}D(u),\qquad
 t^{-1}F'(tu)[u]=t^{p-2}\|u\|_p^p.
\]
Since $p>2$, we conclude that \textup{(H1)} holds.

To verify \textup{(H2)}, let $v\in H_k$ and write
$v=\sum\limits_{i=1}^k a_i\varphi_i$ with $a_i\in\mathbb R$.
By the eigenvalue equations $-\Delta\varphi_i=\lambda_i\varphi_i$
and the orthonormality of the eigenfunctions in $L^2(\Omega)$,
we obtain
\[
 A(v)=\sum\limits_{i=1}^k \lambda_i a_i^2
 \le \lambda_k\sum\limits_{i=1}^k a_i^2
 =\lambda_k M(v).
\]
Thus \textup{(H2)} holds with $\Lambda_k=\lambda_k$.

We next verify \textup{(H3)}.
Let $q:=\frac{p}{p-2}$. By \eqref{eq:range}, it follows that $q>1$
and $q\ge\frac{N}{2}$ if $N\ge3$.
For every $u\in X\setminus\{0\}$, $\omega\ge0$ and $v\in X$,
direct calculations yield
\[
 \left(J''(u)-\frac{\omega}{2}M''(u)\right)[v,v]
 =Q_{\omega,(p-1)|u|^{p-2}}(v).
\]
By Lemma~\ref{lem:count} and the definition of $D$,
for every $n\ge1$ and $\eta\in(0,1)$, we obtain
\[
\begin{aligned}
 &m^*\!\left(J''(u)-\frac{\omega}{2}M''(u),
 H_n\cap\ker M'(u)\right)\\
 &\quad\le m^*\!\left(Q_{\omega,(p-1)|u|^{p-2}},X\right)\\
 &\quad\le N_\Omega\!\left(\frac{\omega}{1-\eta}\right)
 +C_3\eta^{-\frac{N}{2}}
 \big\|(p-1)|u|^{p-2}\big\|_q^{\frac{N}{2}}\\
 &\quad\le N_\Omega\!\left(\frac{\omega}{1-\eta}\right)
 +C_8\eta^{-\frac{N}{2}}
 D(u)^{\frac{N(p-2)}{2p}},
\end{aligned}
\]
where $C_8>0$ depends only on $\Omega$, $N$ and $p$.
Hence \eqref{eq:abstractindex} holds with
$\mathcal N:=N_\Omega$,
$G(t):=t^{\frac{N(p-2)}{2p}}$ for $t\ge0$
and $C_2(\eta):=C_8\eta^{-\frac{N}{2}}$.

It remains to verify that $\mathcal N$ and $G$ satisfy
\eqref{eq:abstractgrowth}. By Weyl's law for the Dirichlet Laplacian
\cite[Theorem~3.3.1]{LMP}, it follows that
\begin{equation}\label{eq:weyl}
 N_\Omega(t)\sim
 \frac{|\Omega|\,|B_1(0)|}{(2\pi)^N}t^{\frac{N}{2}}
 \quad\text{as }t\to+\infty.
\end{equation}
For every $\delta\in(0,1)$, we have
$N_\Omega((1-\delta)\lambda_k)<k\le N_\Omega(\lambda_k)$.
Dividing by $N_\Omega(\lambda_k)$ and using \eqref{eq:weyl},
we obtain
\[
 (1-\delta)^{\frac{N}{2}}
 \le\liminf\limits_{k\to+\infty}\frac{k}{N_\Omega(\lambda_k)}
 \le\limsup\limits_{k\to+\infty}\frac{k}{N_\Omega(\lambda_k)}
 \le1.
\]
Letting $\delta\downarrow0$, we deduce that
$N_\Omega(\lambda_k)\sim k$.
Consequently, for every fixed $\tau>0$,
\begin{equation}\label{eq:weylratio}
 \lim\limits_{k\to+\infty}\frac{N_\Omega(\tau\lambda_k)}{k}
 =\lim\limits_{k\to+\infty}
 \frac{N_\Omega(\tau\lambda_k)}{N_\Omega(\lambda_k)}
 =\tau^{\frac{N}{2}}.
\end{equation}
In particular, the first condition in \eqref{eq:abstractgrowth}
holds for every $\tau\in(0,1)$.
By \eqref{eq:weyl} and
$N_\Omega(\lambda_k)\sim k$, we also have
\[
 \lambda_k^{\frac{N}{2}}
 \sim\frac{(2\pi)^N}{|\Omega|\,|B_1(0)|}k.
\]
Thus, for every fixed $b>0$, we obtain
\[
 \frac{G(b\lambda_k)}{k}
 =\frac{(b\lambda_k)^{\frac{N(p-2)}{2p}}}{k}
 \le C_9k^{-\frac{2}{p}}\to0,
\]
where $C_9>0$ depends only on $\Omega$, $N$, $p$ and $b$. This proves \textup{(H3)}.
In particular, when $N\ge3$ and $p=2^*$,
we have $q=\frac{N}{2}$ and $G(t)=t$.
The second condition in \eqref{eq:abstractgrowth}
then follows from $\lambda_k=o(k)$.

Finally, we verify \textup{(H4)}.
Let $z_j\rightharpoonup u$ in $X$.
By the compact embedding of $X$ into $L^2(\Omega)$,
we have $z_j\to u$ in $L^2(\Omega)$. Consequently,
\[
 M(z_j)\to M(u),\qquad
 M'(z_j)[v]\to M'(u)[v]
 \quad\text{for every }v\in X.
\]
Moreover, by the continuous embedding of $X$ into
$L^p(\Omega)$ and the weak lower semicontinuity of
the $L^p$ norm, we obtain
\[
 D(u)\le\liminf\limits_{j\to+\infty}D(z_j).
\]
Passing to a subsequence, we may assume that
$z_j\to u$ almost everywhere in $\Omega$.
Consequently,
\[
 |z_j|^{p-2}z_j\to |u|^{p-2}u
 \quad\text{almost everywhere in }\Omega.
\]
By the Sobolev embedding and the boundedness of
$(z_j)$ in $X$, we have
\[
 \big\||z_j|^{p-2}z_j\big\|_{\frac{p}{p-1}}
 =\|z_j\|_p^{p-1}\le C.
\]
Since $\frac{p}{p-1}>1$, the almost everywhere
convergence and the above bound imply that
\[
 |z_j|^{p-2}z_j\rightharpoonup |u|^{p-2}u
 \quad\text{in }L^{\frac{p}{p-1}}(\Omega).
\]
Together with the weak convergence in $X$ and
the continuous embedding of $X$ into $L^p(\Omega)$,
this yields $J'(z_j)[v]\to J'(u)[v]$ for every
$v\in X$. Thus \textup{(H4)} holds.

Since $D(u)>0$ for every $u\ne0$, by
Theorem~\ref{thm:banach}, for all sufficiently large $k$,
there exists a pair
$(u_k,\omega_k)\in\mathcal S_c\times(0,\lambda_k)$
such that
\[
 J'(u_k)=\frac{\omega_k}{2}M'(u_k).
\]
Thus $(u_k,\omega_k)$ is a solution of \eqref{eq:problem}.
Moreover, by \eqref{eq:abstractsol} and \eqref{eq:abstractlim},
we have
\begin{equation}\label{eq:limenergy}
 J(u_k)=\frac{c\omega_k}{2}+D(u_k)
 \le\frac{c\lambda_k}{2},\qquad
 \frac{\omega_k}{\lambda_k}\to1,\qquad
 \frac{2J(u_k)}{c\lambda_k}\to1.
\end{equation}

We next show that $u_k$ changes sign for all sufficiently
large $k$. Let $(u,\omega)$ be a one-signed solution of
\eqref{eq:problem}. Replacing $u$ by $-u$ if necessary,
we may assume that $u\ge0$ almost everywhere in $\Omega$.
Testing \eqref{eq:problem} with $\varphi_1$ and using the
eigenvalue equation for $\varphi_1$, we obtain
\[
 (\lambda_1-\omega)\int_\Omega u\varphi_1\,dx
 =\int_\Omega u^{p-1}\varphi_1\,dx.
\]
Since $\|u\|_2^2=c>0$ and $\varphi_1>0$ in $\Omega$,
we deduce that $\omega<\lambda_1$.
On the other hand, it follows from \eqref{eq:limenergy}
that $\omega_k\to+\infty$.
Hence there exists an integer $k_0(c)\ge1$ such that
$u_k$ changes sign for every $k\ge k_0(c)$.
Since $J(u_k)\to+\infty$, we can extract a subsequence
$(u_{k_j})$ with $k_j\ge k_0(c)$ such that
$J(u_{k_j})<J(u_{k_{j+1}})$
for every $j\ge1$.
By the evenness of $J$, we conclude that
$u_{k_i}\ne\pm u_{k_j}$ whenever $i\ne j$.
This completes the proof.
\end{proof}

\begin{proof}[Proof of Corollary~\ref{cor:nonradial}]
Fix $c>0$ and write $B:=\Omega$.
Without loss of generality, we may assume that $B$ is
centered at the origin. Set $B^+:=B\cap\{x_1>0\}$ and
define $\sigma(x_1,x'):=(-x_1,x')$ for $x=(x_1,x')\in B$. For $U=B$ or $B^+$, we denote by $J_U$ the energy
functional defined by \eqref{eq:energy} with $\Omega=U$.
Since $B^+$ is a bounded connected Lipschitz domain,
applying Theorem~\ref{thm:exist} with $\Omega=B^+$ and
$\frac{c}{2}$ in place of $c$, we obtain a sequence of
solutions $(w_j,\omega_j)\in H_0^1(B^+)\times\mathbb R$
such that
\[
 \int_{B^+}w_j^2\,dx=\frac{c}{2},\qquad
 J_{B^+}(w_j)<J_{B^+}(w_{j+1}),\qquad
 J_{B^+}(w_j)\to+\infty.
\]
For each $j\ge1$, we define the odd extension of $w_j$ to
$B$ by
\[
 u_j(x):=
 \begin{cases}
  w_j(x), & x_1>0,\\
  0, & x_1=0,\\
  -w_j(\sigma(x)), & x_1<0.
 \end{cases}
\]
As $w_j\in H_0^1(B^+)$, we get $u_j\in H_0^1(B)$.

We claim that $(u_j,\omega_j)$ is a solution of
\eqref{eq:problem} in $B$.
Indeed, for every $\varphi\in C_c^\infty(B)$, let
$\psi:=(\varphi-\varphi\circ\sigma)|_{B^+}$.
Since $\psi$ vanishes both on the spherical part
of $\partial B^+$ and on the reflecting hyperplane,
we have $\psi\in H_0^1(B^+)$.
Testing the equation satisfied by $w_j$ with $\psi$, we obtain
\[
\begin{aligned}
 \int_B\nabla u_j\cdot\nabla\varphi\,dx
 &=\int_{B^+}\nabla w_j\cdot\nabla\psi\,dx\\
 &=\int_{B^+}(\omega_jw_j+|w_j|^{p-2}w_j)\psi\,dx\\
 &=\int_B(\omega_ju_j+|u_j|^{p-2}u_j)\varphi\,dx.
\end{aligned}
\]
By density, the above equality holds for every
$\varphi\in H_0^1(B)$.
Moreover, by the definition of $u_j$,
\[
 \int_B u_j^2\,dx=2\int_{B^+}w_j^2\,dx=c,\qquad
 J_B(u_j)=2J_{B^+}(w_j).
\]
Thus $(u_j,\omega_j)$ is a normalized solution of
\eqref{eq:problem} and $J_B(u_j)$ increases strictly
to $+\infty$.

Finally, since $u_j\not\equiv0$ and
$u_j\circ\sigma=-u_j$, we conclude that $u_j$ changes sign.
If $u_j$ were radial, we would have
$u_j\circ\sigma=u_j$, a contradiction.
Hence $u_j$ is nonradial.
By the evenness of $J_B$, we also have
$u_i\ne\pm u_j$ whenever $i\ne j$.
This completes the proof.
\end{proof}

To prove Theorem~\ref{thm:asym}, we first express
the constrained Morse index in terms of the quadratic
form $Q_{\omega,V}$ and establish a spectral counting
estimate for varying potentials and subspaces.

Let $(u,\omega)$ be a solution of \eqref{eq:problem}.
 Recall that
\[
 T_u\mathcal S_c
 =\ker M'(u)
 =\{v\in X:(u,v)_2=0\}.
\]
Since $J'(u)=\frac{\omega}{2}M'(u)$, for every
$v\in T_u\mathcal S_c$, we have
\begin{equation}\label{eq:constrainedHessian}
 d^2(J|_{\mathcal S_c})(u)[v,v]
 =J''(u)[v,v]-\frac{\omega}{2}M''(u)[v,v]
 =Q_{\omega,(p-1)|u|^{p-2}}(v).
\end{equation}
Thus, in the notation of Section~\ref{sec:principle}, the constrained Morse index and the constrained
augmented Morse index of $u$ are given by
\[
 m_c^-(u)=m^-\!\left(Q_{\omega,(p-1)|u|^{p-2}},
 T_u\mathcal S_c\right),\qquad
 m_c^*(u)=m^*\!\left(Q_{\omega,(p-1)|u|^{p-2}},
 T_u\mathcal S_c\right).
\]
Since both the potential $(p-1)|u_k|^{p-2}$ and the
tangent space $T_{u_k}\mathcal S_c$ depend on $k$,
we establish the following variant of Weyl's law.

\begin{proposition}\label{prop:weyl}
Let $1<q<+\infty$ with $q\ge\frac{N}{2}$ if $N\ge3$.
Let $(\omega_j)$ be a sequence of positive numbers such that
$\omega_j\to+\infty$.
For each $j\ge1$, let $0\le V_j\in L^q(\Omega)$ and let
$Y_j\subseteq H_0^1(\Omega)$ be a closed subspace of finite
codimension.
Assume that
\[
 \|V_j\|_q=o(\omega_j),\qquad
 \operatorname{codim}_{H_0^1(\Omega)}Y_j
 =o(\omega_j^{\frac{N}{2}})
 \quad\text{as }j\to+\infty.
\]
Then
\begin{equation}\label{eq:weylindex}
 m^-(Q_{\omega_j,V_j},Y_j)
 \sim m^*(Q_{\omega_j,V_j},Y_j)
 \sim\frac{|\Omega|\,|B_1(0)|}{(2\pi)^N}
 \omega_j^{\frac{N}{2}}
 \quad\text{as }j\to+\infty.
\end{equation}
\end{proposition}

\begin{proof}
Fix $\eta\in(0,1)$. For all sufficiently large $j$, set
\[
 W_j:=\operatorname{span}\{\varphi_i:
 \lambda_i\le(1-\eta)\omega_j\}.
\]
Then 
$\dim W_j=N_\Omega((1-\eta)\omega_j)$ and 
$\|\nabla v\|_2^2\le(1-\eta)\omega_j\|v\|_2^2$ for every $v\in W_j$.
Since $V_j\ge0$, for every $v\in W_j\setminus\{0\}$,
we have
\[
 Q_{\omega_j,V_j}(v)
 \le\|\nabla v\|_2^2-\omega_j\|v\|_2^2
 \le-\eta\omega_j\|v\|_2^2<0.
\]
Thus $Q_{\omega_j,V_j}$ is negative definite on $W_j\cap Y_j$.
It follows from the definition of $m^-$ that
\begin{equation}\label{eq:weyllower}
 m^-(Q_{\omega_j,V_j},Y_j)
 \ge\dim(W_j\cap Y_j)
 \ge\dim W_j-\operatorname{codim}_X Y_j
 =N_\Omega((1-\eta)\omega_j)
 -\operatorname{codim}_X Y_j.
\end{equation}

For the upper bound, we apply \eqref{eq:indexupper}
to obtain
\begin{equation}\label{eq:weylupper}
 m^*(Q_{\omega_j,V_j},Y_j)
 \le m^*(Q_{\omega_j,V_j},X)
 \le N_\Omega\!\left(\frac{\omega_j}{1-\eta}\right)
 +C_3\eta^{-\frac{N}{2}}
 \|V_j\|_q^{\frac{N}{2}}.
\end{equation}
By \eqref{eq:weyl} and the assumptions on $V_j$ and $Y_j$,
we get
\[
 \lim\limits_{j\to+\infty}
 \frac{\|V_j\|_q^{\frac{N}{2}}}{N_\Omega(\omega_j)}=0,
 \qquad
 \lim\limits_{j\to+\infty}
 \frac{\operatorname{codim}_X Y_j}{N_\Omega(\omega_j)}=0.
\]
Dividing \eqref{eq:weyllower} and \eqref{eq:weylupper} by
$N_\Omega(\omega_j)$ and using \eqref{eq:weyl} again,
we deduce that
\[
 (1-\eta)^{\frac{N}{2}}
 \le\liminf\limits_{j\to+\infty}
 \frac{m^-(Q_{\omega_j,V_j},Y_j)}{N_\Omega(\omega_j)}
 \le\limsup\limits_{j\to+\infty}
 \frac{m^*(Q_{\omega_j,V_j},Y_j)}{N_\Omega(\omega_j)}
 \le\frac{1}{(1-\eta)^{\frac{N}{2}}}.
\]
Letting $\eta\downarrow0$ and recalling that
$m^-(Q_{\omega_j,V_j},Y_j)\le m^*(Q_{\omega_j,V_j},Y_j)$,
we conclude that
\[
 m^-(Q_{\omega_j,V_j},Y_j)
 \sim m^*(Q_{\omega_j,V_j},Y_j)
 \sim N_\Omega(\omega_j).
\]
Hence \eqref{eq:weylindex} follows from \eqref{eq:weyl}.
\end{proof}

\begin{proof}[Proof of Theorem~\ref{thm:asym}]
Fix $c>0$ and consider the family $(u_k,\omega_k)$
constructed in the proof of Theorem~\ref{thm:exist}
before passing to the subsequence with strictly
increasing energies.
In view of \eqref{eq:limenergy}, it remains to
establish the asymptotic relation $m_c^-(u_k)\sim k$.

By the definition of $D$ and \eqref{eq:limenergy},
we have
\[
 0\le\frac{p-2}{p}\frac{\|u_k\|_p^p}{c\lambda_k}
 =\frac{2D(u_k)}{c\lambda_k}
 \le1-\frac{\omega_k}{\lambda_k}\to0.
\]
Consequently, $\|u_k\|_p^p=o(\lambda_k)$.

Since $\omega_k\sim\lambda_k$
and $\lambda_k\to+\infty$, we obtain
\[
 \big\|(p-1)|u_k|^{p-2}\big\|_{\frac{p}{p-2}}
 =(p-1)\left(\|u_k\|_p^p\right)^{\frac{p-2}{p}}
 =o\!\left(\omega_k^{\frac{p-2}{p}}\right)
 =o(\omega_k).
\]
Moreover, $T_{u_k}\mathcal S_c$ is a hyperplane in $X$,
and hence
$\operatorname{codim}_X T_{u_k}\mathcal S_c
=1=o(\omega_k^{\frac{N}{2}})$.
Thus, applying Proposition~\ref{prop:weyl} with
$V_k=(p-1)|u_k|^{p-2}$ and $Y_k=T_{u_k}\mathcal S_c$
and using \eqref{eq:constrainedHessian}, we deduce that
\[
 m_c^-(u_k)\sim m_c^*(u_k)
 \sim\frac{|\Omega|\,|B_1(0)|}{(2\pi)^N}
 \omega_k^{\frac{N}{2}}.
\]
Finally, by \eqref{eq:weyl}, \eqref{eq:weylratio} and
$\omega_k\sim\lambda_k$, we conclude that
\[
 m_c^-(u_k)\sim m_c^*(u_k)
 \sim N_\Omega(\lambda_k)\sim k.
\]
This completes the proof.
\end{proof}

\begin{remark}
The proof of Theorems~\ref{thm:exist} and
\ref{thm:asym} also applies to the mass-subcritical
case $2<p<2+\frac{4}{N}$.
We have restricted our attention to the mass-critical
and mass-supercritical cases because the main
difficulty addressed in this paper is the removal
of the smallness assumptions on the prescribed mass.
\end{remark}

\appendix
\section{A finite-dimensional critical point theorem}\label{app:sphere} In this appendix, we establish the critical point
selection result used in the proof of
Lemma~\ref{lem:galerkin-selection}.
We begin with a corresponding result for even
functions on the unit sphere.

Let $V$ be a finite-dimensional real inner product space
with inner product $\langle\cdot,\cdot\rangle_V$ and
induced norm $\|\cdot\|_V$. For every linear subspace
$Y\subseteq V$, set
\[
 S(Y):=\{y\in Y:\|y\|_V=1\}.
\]
For each $v\in S(V)$, the tangent space to $S(V)$ at $v$ is
\[
 T_vS(V)=\{\xi\in V:\langle\xi,v\rangle_V=0\}=v^\perp.
\]
We equip $S(V)$ with the Riemannian metric induced by
$\langle\cdot,\cdot\rangle_V$. For every integer $m\ge1$,
let $\operatorname{Hom}(V,\mathbb R^m)$ denote the space
of linear maps from $V$ to $\mathbb R^m$.

\begin{proposition}\label{prop:sphere}
Let $h\in C^2(S(V),\mathbb R)$ be even and let $Y\subseteq V$ be a linear subspace of dimension $k\ge1$.
There exists a critical point $v\in S(V)$ such that
\[
 h(v)\le\max_{S(Y)}h,\qquad m^*(d_S^2h(v),T_vS(V))\ge k-1,
\]
where $d_S^2h(v)$ is the Hessian on the sphere.
\end{proposition}
\begin{proof}
If $k=1$, the conclusion follows by taking
a global minimizer of $h$ on $S(V)$.
Hence we may assume that $k\ge2$.

We first consider the case where $h$ is a
smooth Morse function. Set
\[
 K:=\{v\in S(V):h(v)\le\max_{y\in S(Y)}h(y)\}.
\]
Since $h$ is Morse, the indices $m^*$ and $m^-$ agree at each
critical point. It therefore suffices to find a critical point
$v\in K$ such that $m^-(d_S^2h(v),T_vS(V))\ge k-1$. 
Suppose, by contradiction, that
$m^-(d_S^2h(p),T_pS(V))\le k-2$
for every $p\in K$ with $dh(p)=0$.

Let $\nabla_S h$ denote the Riemannian gradient
of $h$ on $S(V)$, and let $\phi_t$ be the
associated negative gradient flow:
\[
\left\{
\begin{aligned}
 \frac{d}{dt}\phi_t(v) &= -\nabla_S h(\phi_t(v)),\\
 \phi_0(v) &= v.
\end{aligned}
\right.
\]
Since $S(V)$ is compact, this flow is defined for every
$t\in\mathbb R$. For each critical point $p$ of $h$, we define its unstable
manifold by
\[
 W^u(p)
 :=
 \left\{
 q\in S(V):
 \lim\limits_{t\to+\infty}\phi_{-t}(q)=p
 \right\}.
\]
From the evenness of $h$ and uniqueness of the flow, we have $\phi_t(-v)=-\phi_t(v)$.
Moreover,
\[
 \frac{d}{dt}h(\phi_t(v))
 =-\|\nabla_S h(\phi_t(v))\|_V^2
 \le0,
\]
and thus $\phi_t(K)\subseteq K$ for every $t\ge0$. 

By the unstable manifold theorem \cite{HPS},
for every critical point $p$ of $h$, the unstable
manifold $W^u(p)$ is a smooth immersed submanifold
of $S(V)$ with
\[
 \dim W^u(p)
 =m^-(d_S^2h(p),T_pS(V)).
\]
By our contradiction assumption,
\[
 \dim W^u(p)\le k-2
 \qquad\text{for every critical point }p\in K.
\]
Since $h$ is Morse on the compact sphere $S(V)$,
it has finitely many critical points. Moreover,
by second countability, each $W^u(p)$ admits a
countable family of smooth local parametrizations
\cite[Proposition~A.16]{Lee}.
Combining these families for all critical points
$p\in K$, we obtain smooth maps
$f_\ell:U_\ell\to S(V)$, where each $U_\ell$
is open in $\mathbb R^{d_\ell}$ with $d_\ell\le k-2$. Their images
satisfy
\[
 \bigcup_{\substack{p\in K\\dh(p)=0}}W^u(p)
 \subseteq
 \bigcup_{\ell\in\mathbb N}f_\ell(U_\ell).
\]

Using the dimension bound above, we construct a
linear map $L\in\operatorname{Hom}(V,\mathbb R^{k-1})$
such that $\ker L\cap W^u(p)=\varnothing$
for every critical point $p\in K$.
We identify $\operatorname{Hom}(V,\mathbb R^{k-1})$
with a Euclidean space and equip it with the
corresponding Lebesgue measure.
For each $\ell\in\mathbb N$, define
\[
 F_\ell:
 \operatorname{Hom}(V,\mathbb R^{k-1})\times U_\ell
 \longrightarrow
 \mathbb R^{k-1},
 \qquad
 F_\ell(P,x)=P f_\ell(x).
\]
For $H\in\operatorname{Hom}(V,\mathbb R^{k-1})$,
we have
\[
 D_PF_\ell(P,x)[H]=Hf_\ell(x).
\]
We claim that $D_PF_\ell(P,x)$ is surjective. Indeed, given $a\in\mathbb R^{k-1}$, define $H:V\to\mathbb R^{k-1}$ by
\[
 H(v):=\langle v,f_\ell(x)\rangle_V a.
\]
Since $f_\ell(x)\in S(V)$, we have
$Hf_\ell(x)=a$.
Thus $F_\ell$ is a submersion, so $0$ is a regular value of $F_\ell$. By the regular level set theorem \cite[Corollary~5.14]{Lee},
$F_\ell^{-1}(0)$ is a smooth submanifold of
$\operatorname{Hom}(V,\mathbb R^{k-1})\times U_\ell$, and 
\begin{equation}\label{eq:dim}
 \dim F_\ell^{-1}(0)=
 \dim\operatorname{Hom}(V,\mathbb R^{k-1})
 +\dim U_\ell-(k-1)\le
 \dim\operatorname{Hom}(V,\mathbb R^{k-1})-1.
\end{equation}

Let $\pi_\ell:F_\ell^{-1}(0)\to
\operatorname{Hom}(V,\mathbb R^{k-1})$ be the projection onto the
first factor, given by $\pi_\ell(P,x)=P$. 
From \eqref{eq:dim}, the differential of $\pi_\ell$ is nowhere surjective. Hence every point
of $F_\ell^{-1}(0)$ is a critical point of $\pi_\ell$. By Sard's theorem, $\pi_\ell(F_\ell^{-1}(0))$ has measure zero in
$\operatorname{Hom}(V,\mathbb R^{k-1})$ for each $\ell\in\mathbb N$.
Thus
$\bigcup\limits_{\ell\in\mathbb N}\pi_\ell(F_\ell^{-1}(0))$
also has measure zero.
We may therefore choose
\[
 L\in\operatorname{Hom}(V,\mathbb R^{k-1})
 \setminus
 \bigcup_{\ell\in\mathbb N}
 \pi_\ell\bigl(F_\ell^{-1}(0)\bigr).
\]
Since the images of the $f_\ell$ cover all the relevant unstable
manifolds, we have $\ker L\cap W^u(p)=\varnothing$ for every critical
point $p\in K$.

For every integer $j\ge1$, the map
$y\mapsto L\phi_j(y)$ from $S(Y)$ to
$\mathbb R^{k-1}$ is continuous and odd, since
\[
 L\phi_j(-y)=-L\phi_j(y)
 \qquad\text{for every }y\in S(Y).
\]
Since $\dim Y=k$, an orthonormal basis of $Y$
identifies $S(Y)$ with $\mathbb S^{k-1}$,
preserving the antipodal map.
The Borsuk--Ulam theorem \cite{Matousek}
therefore yields $y_j\in S(Y)$ such that
\[
 L\phi_j(y_j)=0.
\]
Since $S(Y)\subseteq K$ and $\phi_j(K)\subseteq K$,
it follows that
\[
 \phi_j(y_j)\in K\cap\ker L.
\]
By the compactness of $K\cap\ker L$, we may pass
to a subsequence such that
\[
 \phi_j(y_j)\to z\in K\cap\ker L.
\]

It is therefore enough to show that $z\in W^u(p_*)$ for some critical
point $p_*\in K$, which would contradict the choice of $L$.
For each fixed $t\ge0$, the flow property and continuity imply that
$\phi_{-t}(z)=\lim\limits_{j\to+\infty}\phi_{j-t}(y_j)$. For sufficiently
large $j$, we have $j-t\ge0$ and hence $\phi_{j-t}(y_j)\in K$.
Since $K$ is closed, we obtain $\phi_{-t}(z)\in K$ for every $t\ge0$.
Moreover, 
\[\frac{d}{dt}h(\phi_{-t}(z))
=\|\nabla_S h(\phi_{-t}(z))\|_V^2\ge0,\]
so $t\mapsto h(\phi_{-t}(z))$
is nondecreasing and $h(\phi_{-t}(z))\le\max\limits_{y\in S(Y)}h(y)$ for every $t\ge0$.
Hence $\lim\limits_{t\to+\infty}h(\phi_{-t}(z))$
exists.

Define the backward limit set of $z$ by
\[
 \alpha(z):=
 \bigcap_{T>0}
 \overline{\{\phi_{-t}(z):t\ge T\}}.
\]
Since the backward orbit of $z$ lies in the compact
set $K$ and $h$ is nondecreasing along this orbit,
$\alpha(z)$ is nonempty,
compact and connected.

Let $w\in\alpha(z)$ and choose a sequence
$t_n\to+\infty$ such that $\phi_{-t_n}(z)\to w$.
Since $h(\phi_{-t}(z))$ has a limit as $t\to+\infty$,
the continuity of $h$ and $\phi_1$ yields
\[
 0=h(w)-h(\phi_1(w))
 =\int_0^1
   \left\|\nabla_S h(\phi_t(w))\right\|_V^2\,dt.
\]
Hence $\nabla_S h(w)=0$, and therefore
$\alpha(z)\subseteq\{w\in K:dh(w)=0\}$.
The set on the right is finite, while $\alpha(z)$ is nonempty and
connected. Thus $\alpha(z)=\{p_*\}$ for some critical point $p_*\in K$.
By compactness of $K$, we then have $\phi_{-t}(z)\to p_*$ as
$t\to+\infty$, and hence $z\in W^u(p_*)$. Since
$z\in\ker L$, this contradicts
$\ker L\cap W^u(p_*)=\varnothing$. This proves the assertion in the Morse case.

We now consider a general even function
$h\in C^2(S(V),\mathbb R)$.
The antipodal action on $S(V)$ is free, so the
real projective space $S(V)/\{\pm1\}$ is a compact
smooth manifold and the canonical projection
\[
 \pi:S(V)\to S(V)/\{\pm1\}
\]
is a local diffeomorphism.
By the evenness of $h$, there exists a
$C^2$ function $\bar h$ on this manifold such that
$h=\bar h\circ\pi$.
By smooth Morse approximation \cite{Hirsch},
we can choose smooth Morse functions $\bar h_j$
converging to $\bar h$ in $C^2$.
The pullbacks $h_j:=\bar h_j\circ\pi$ are therefore
smooth even Morse functions and satisfy
\[
 h_j\to h\quad\text{in }C^2(S(V)).
\]
Applying the conclusion already proved for smooth
even Morse functions to each $h_j$, we obtain
$v_j\in S(V)$ such that
\begin{equation}\label{eq:hj}
 dh_j(v_j)=0,\qquad
 h_j(v_j)\le\max_{S(Y)}h_j,\qquad
 m^-(d_S^2h_j(v_j),T_{v_j}S(V))\ge k-1.
\end{equation}
Thus, we can choose orthonormal vectors
$e_{j,1},\ldots,e_{j,k-1}\in T_{v_j}S(V)$
spanning a subspace on which $d_S^2h_j(v_j)$
is negative definite.
By the compactness of $S(V)$, we may pass to a
subsequence such that
\[
 v_j\to v,\qquad
 e_{j,i}\to e_i
 \quad\text{for }i=1,\ldots,k-1.
\]
Passing to the limit in
\[
 \langle e_{j,i},v_j\rangle_V=0,\qquad
 \langle e_{j,i},e_{j,l}\rangle_V=\delta_{il},
\]
we see that $e_1,\ldots,e_{k-1}$ are orthonormal
vectors in $T_vS(V)$.
By \eqref{eq:hj} and the $C^2$ convergence of
$h_j$ to $h$, we obtain $dh(v)=0$ and
\[
 h(v)=\lim\limits_{j\to+\infty}h_j(v_j)
 \le \lim\limits_{j\to+\infty}\max_{S(Y)}h_j
 =\max_{S(Y)}h.
\]
For arbitrary $a_1,\ldots,a_{k-1}\in\mathbb R$, we also have
\[
d_S^2h(v)
 \left[
 \sum_{i=1}^{k-1}a_i e_i,
 \sum_{i=1}^{k-1}a_i e_i
 \right]
=
 \lim\limits_{j\to+\infty}
 d_S^2h_j(v_j)
 \left[
 \sum_{i=1}^{k-1}a_i e_{j,i},
 \sum_{i=1}^{k-1}a_i e_{j,i}
 \right]
 \le0.
\]
Thus $d_S^2h(v)$ is nonpositive on the $(k-1)$-dimensional subspace
$\operatorname{span}\{e_1,\ldots,e_{k-1}\}\subseteq T_vS(V)$, and hence
\[
 m^*(d_S^2h(v),T_vS(V))\ge k-1.
\]
This completes the proof.
\end{proof}

By maximizing an even functional along each ray,
we can apply Proposition~\ref{prop:sphere} to obtain
the following critical point selection result in
finite-dimensional spaces.

\begin{lemma}\label{lem:radial}
Let $V$ be a finite-dimensional real inner product space and let
$Y\subseteq V$ be a $k$-dimensional subspace, where $k\ge1$. Suppose that
$\Phi:V\to\mathbb R$ is even and continuous, with
$\Phi\in C^2(V\setminus\{0\})$.
Assume that, for every $v\in V\setminus\{0\}$, the function
$t\mapsto\Phi(tv)$ has a unique critical point in $(0,+\infty)$, and
that this critical point is a nondegenerate global maximum. Then there
exists $z\in V\setminus\{0\}$ such that
\[
 \Phi'(z)=0,\qquad
 \Phi(z)\le\sup_{y\in Y}\Phi(y),\qquad
 m^*(\Phi''(z),V)\ge k.
\]
\end{lemma}

\begin{proof}
For every $v\in S(V)$, let $t(v)>0$ be the unique
critical point of the function $t\mapsto\Phi(tv)$.
Define
\[
 H(t,v):=\Phi'(tv)[v],
 \qquad (t,v)\in(0,+\infty)\times S(V).
\]
By the assumptions on $\Phi$, we have $H\in C^1$ and
\[
 H(t(v),v)=0,\qquad
 \partial_t H(t(v),v)=\Phi''(t(v)v)[v,v]<0.
\]
By the implicit function theorem and the uniqueness
of $t(v)$, it follows that $t\in C^1(S(V))$.
 Set $g(v):=t(v)v$ and
$\psi:=\Phi\circ g$. By evenness of $\Phi$ and uniqueness of $t(v)$,
$t(-v)=t(v)$ and $\psi(-v)=\psi(v)$. 
For every $\xi\in T_vS(V)$, 
\begin{equation}\label{eq:dpsi}
 d\psi(v)[\xi]=\Phi'(g(v))[t(v)\xi+dt(v)[\xi]v]=t(v)\Phi'(g(v))[\xi].
\end{equation}
Since $t$ and $\Phi'\circ g$ are
$C^1$, the coefficients of $d\psi$ in local coordinates are $C^1$.
Hence $\psi\in C^2(S(V))$.
By Proposition~\ref{prop:sphere}, there exists a critical point
$v\in S(V)$ such that
\begin{equation}\label{eq:psi}
 \psi(v)\le\max_{y\in S(Y)}\psi(y),
 \qquad
 m^*\!\left(d_S^2\psi(v),T_vS(V)\right)\ge k-1.
\end{equation}

Let $z:=g(v)$. Since $t(v)$ is a critical point of
$t\mapsto\Phi(tv)$, we have $\Phi'(z)[v]=0$.
Moreover, by \eqref{eq:dpsi}, $d\psi(v)=0$ and
$t(v)>0$, it follows that
\[
 \Phi'(z)[\xi]=0
 \qquad\text{for every }\xi\in T_vS(V).
\]
Since $V=\mathbb Rv\oplus T_vS(V)$, every $x\in V$
can be written as $x=av+\xi$, with $a\in\mathbb R$
and $\xi\in T_vS(V)$. Consequently,
\[
 \Phi'(z)[x]
 =a\Phi'(z)[v]+\Phi'(z)[\xi]
 =0.
\]
Thus $\Phi'(z)=0$. Moreover, by \eqref{eq:psi},
\[
 \Phi(z)
 =\psi(v)
 \le\max_{y\in S(Y)}\psi(y)
 =\max_{y\in S(Y)}\Phi(t(y)y)
 \le\sup_{w\in Y}\Phi(w).
\]

It remains to prove the index estimate. Since
$z=t(v)v$ and $\Phi''(z)[v,v]<0$, we have
\[
 \Phi''(z)[z,z]
 =t(v)^2\Phi''(z)[v,v]<0.
\]
Fix $\xi\in T_vS(V)$. Since $g(w)=t(w)w$ and $t(w)$ is a critical point
of $t\mapsto\Phi(tw)$, we have
\[
 \Phi'(g(w))[g(w)]=0
 \qquad\text{for every }w\in S(V).
\]
Differentiating this identity at $v$ in the direction
$\xi$ and using $\Phi'(z)=0$, we obtain
\[
 \Phi''(z)[z,dg(v)[\xi]]=0.
\]
Let $\gamma$ be a smooth curve on $S(V)$ such that
$\gamma(0)=v$ and $\gamma'(0)=\xi$.
Since $d\psi(v)=0$, differentiation of
\eqref{eq:dpsi} along $\gamma$ at $s=0$, together
with $\Phi'(z)=0$, yields
\[
\begin{aligned}
 d_S^2\psi(v)[\xi,\xi]
 &=\left.
   \frac{d^2}{ds^2}\psi(\gamma(s))
   \right|_{s=0}\\
 &=t(v)\Phi''(z)[dg(v)[\xi],\xi]\\
 &=\Phi''(z)
   [dg(v)[\xi],dg(v)[\xi]-dt(v)[\xi]v]\\
 &=\Phi''(z)[dg(v)[\xi],dg(v)[\xi]],
\end{aligned}
\]
where the last equality follows from $z=t(v)v$
and $\Phi''(z)[z,dg(v)[\xi]]=0$.

By \eqref{eq:psi} and the definition of $m^*$, there
exists a $(k-1)$-dimensional subspace
$W\subseteq T_vS(V)$ such that
$d_S^2\psi(v)[\xi,\xi]\le0$ for every $\xi\in W$.
Hence
\[
 \Phi''(z)[dg(v)[\xi],dg(v)[\xi]]\le0
 \qquad\text{for every }\xi\in W.
\]
Set
\[
 \widetilde W:=\mathbb Rz+dg(v)[W].
\]
If $az+dg(v)[\xi]=0$ for some $a\in\mathbb R$
and $\xi\in W$, then
\[
 0=t(v)\xi+\bigl(at(v)+dt(v)[\xi]\bigr)v.
\]
Since $V=\mathbb Rv\oplus T_vS(V)$ and $t(v)>0$,
we obtain $\xi=0$ and $a=0$. Consequently,
$dg(v)$ is injective on $W$ and
$\widetilde W=\mathbb Rz\oplus dg(v)[W]$.
Hence
\[
 \dim\widetilde W
 =1+\dim dg(v)[W]
 =1+\dim W=k.
\]
For every $w=az+dg(v)[\xi]\in\widetilde W$,
where $a\in\mathbb R$ and $\xi\in W$, we have
\[
\begin{aligned}
 \Phi''(z)[w,w]
 &=a^2\Phi''(z)[z,z]
 +2a\Phi''(z)[z,dg(v)[\xi]]\\
 &\quad+\Phi''(z)[dg(v)[\xi],dg(v)[\xi]]
 \le0.
\end{aligned}
\]
Thus $\Phi''(z)$ is nonpositive on the
$k$-dimensional subspace $\widetilde W$,
and therefore $m^*(\Phi''(z),V)\ge k$.
\end{proof}

\section*{Acknowledgements}
This work was partially supported by the National
Natural Science Foundation of China
(No.~12471102), the NSF of Jilin Province
(No.~20250102004JC), and the Research Project
of the Education Department of Jilin Province
(No.~JJKH20250296KJ).

\section*{Statements and Declarations}

\subsection*{Competing interests}
The authors declare that they have no competing interests.

\subsection*{Data availability}
No datasets were generated or analysed during this study.

\subsection*{Author contributions}
Both authors contributed equally to the analysis,
writing and revision of the manuscript.
Both authors read and approved the final version.

\subsection*{Declaration of generative AI and AI-assisted
technologies}
During the preparation of this work, the authors
used ChatGPT (OpenAI) to assist in developing the
mathematical arguments and proofs and to improve
the presentation of the manuscript.
The authors reviewed and verified the mathematical
arguments, revised the manuscript as necessary,
and take full responsibility for its content.

\end{document}